\documentclass[11pt]{article}

\usepackage{amsmath, amsthm, amssymb, tikz, hyperref, enumitem,array,mathtools}
\usepackage{amsfonts}
\usepackage{fullpage}

\newtheorem{theorem}{Theorem}[section]
\newtheorem{proposition}[theorem]{Proposition}
\newtheorem{lemma}[theorem]{Lemma}
\newtheorem{corollary}[theorem]{Corollary}

\newtheorem{question}[theorem]{Question}

\theoremstyle{definition}
\newtheorem{example}[theorem]{Example}  
\newtheorem{definition}[theorem]{Definition}   
\newtheorem{remark}[theorem]{Remark}

\DeclareMathOperator{\st}{st}
\DeclareMathOperator{\cAv}{cAv}
\DeclareMathOperator{\Av}{Av}
\DeclareMathOperator{\cav}{cav}
\DeclareMathOperator{\cyc}{cyc}

\renewcommand{\S}{\mathcal{S}}
\newcommand{\C}{\mathcal{C}}
\newcommand{\M}{\mathcal{M}}
\newcommand{\card}[1]{\left|#1\right|}
\newcommand{\ubrack}[1]{\underbracket[0.2mm][0.2mm]{#1}}
\DeclareMathOperator{\col}{col}
\newcommand{\cycW}{\overset{\text{cyc}}{\sim}} 
\renewcommand{\sc}{\widehat} 
\DeclareMathOperator{\Fib}{Fib}
\DeclareMathOperator{\Cat}{Cat}
\newcommand{\twoline}[2]{\substack{  \displaystyle #1 \\  \displaystyle #2 }}
\newcommand{\threeline}[3]{\substack{  \displaystyle #1 \\  \displaystyle #2 \\  \displaystyle #3 }}

\usepackage[backend=biber,doi=false,isbn=false,url=false]{biblatex}
\title{Cycle-avoidance in permutations}
\author{Sergi Elizalde~\thanks{Department of Mathematics, Dartmouth College, Hanover, NH, USA. E-mail: {\tt sergi.elizalde@dartmouth.edu}.} 
\and Jeremy Quail~\thanks{Van 't Hoff Institute for Molecular Sciences, University of Amsterdam, Amsterdam, NL.}
\and Puck Rombach~\thanks{Department of Mathematics and Statistics, University of Vermont, Burlington, VT, USA.}}

\date{}

\begin{document}

\maketitle

\begin{abstract}
    We introduce a new notion of pattern containment in permutations, which has a natural definition in terms of their cycle structure. Roughly speaking, $\pi$ cycle-contains $\sigma$ if $\sigma$ can be obtained from $\pi$ by removing some elements from its cycle notation and standardizing the rest, still in cycle notation. Otherwise, we say that $\pi$ cycle-avoids $\sigma$.
    
    We show that this notion of cycle-avoidance has multiple applications in combinatorics. It arises naturally in the study of positroids, where it can be used to give a concise characterization of graphic positroids and ternary positroids. It also gives simple descriptions of several classes of permutations that have appeared in the literature, including shallow (equivalently, unlinked) permutations, unknotted cycles, and $321$-avoiding cycles. In all these cases, cycle-avoidance simplifies existing descriptions using Berman and Tenner's arrow patterns.

    We also initiate the study of cycle-avoidance in permutations from an enumerative perspective. We find generating functions for permutations that cycle-avoid some patterns (and sets of patterns) of size $3$ and $4$. We obtain a new derivation of the algebraic equation satisfied by the generating function for shallow permutations, and we also enumerate graphic positroids by using the fact that they are in bijection with decorated permutations that cycle-avoid certain patterns.
\end{abstract}



\section{Introduction}
\label{sec:intro}

In the classical notion of pattern containment, a permutation $\pi$ contains another permutation $\sigma$ (often called a pattern) if one can remove some elements from the one-line notation of $\pi$ and standardize the remaining elements (i.e., replace the smallest one with $1$, the second smallest with $2$, etc.) to obtain the one-line notation of $\sigma$.
In this paper we introduce a natural variation of this definition, where the key difference is that we consider the cycle notation of permutations instead of their one-line notation. The precise definition of this notion, which we call {\em cycle-containment}, is given in Section~\ref{sec:definitions}.

Unlike other variations that have received a lot of attention in the literature, such as vincular patterns~\cite{generalized}, mesh patterns~\cite{mesh}, or arrow patterns~\cite{Berman_Tenner_2022}, our notion of cycle-avoidance has the advantage that both $\pi$ and $\sigma$ are just permutations, carrying no additional information or restrictions. In particular, one can define an infinite partially ordered set on all permutations, where the order is given by cycle-containment.

Despite its natural definition, the notion of cycle-containment in permutations appears to be new. In the special case where both $\pi$ and $\sigma$ consist of one cycle, our definition recovers the notion of {\em cyclic patterns} used in~\cite{domagalski}, previously called 
{\em cyclic arrangements} in~\cite{vella} and {\em circular permutations} in~\cite{callan}. We will dig deeper into this connection in Section~\ref{sec:cyclic}.
However, as we will see, one needs our general definition, where both $\pi$ and $\sigma$ are arbitrary permutations, in order to be able to characterize interesting families of permutations in terms of cycle-avoidance.

The first example of such a characterization are positroids. Positroids are ordered matroids that can be realized by a real matrix all of whose maximal minors are nonnegative. They were introduced by Postnikov in his study of the totally nonnegative Grassmannian~\cite{postnikov2006total}, 
where he showed that there is a bijection between positroids and {\em decorated permutations}, that is, permutations where each fixed point can have two possible colors. A matroid (and in particular, a positroid) is {\em graphic} if its independent sets correspond to acyclic subsets of edges of some graph.
In a companion paper~\cite{EQR-positroids}, we show that a positroid is graphic if and only if its corresponding permutation (when ignoring the colors of the fixed points) cycle-avoids the three patterns 
\begin{equation}\label{eq:3patterns} (1,3)(2,4), (1,3,5,2,4), (1,4,2,5,3). \end{equation}
This characterization will allow us to enumerate graphic positroids with respect to the size of the ground set and the number of $2$-connected components, by finding the generating function for decorated permutations that cycle-avoid the three patterns in equation~\eqref{eq:3patterns}.
Similarly, we show in~\cite{EQR-positroids} that a positroid is {\em ternary} --- meaning that it can be realized by a matrix with entries in $\mathbb{F}_3$ --- precisely when the corresponding permutation cycle-avoids a certain infinite family of patterns.

Another example of the usefulness of cycle-avoidance arises in the characterization of {\em shallow} permutations. These are the permutations which satisfy equality in the lower bound in the Diaconis--Graham inequality~\cite{diaconis-graham}, which relates three different permutation statistics that measure how far a permutation is from the identity. Shallow permutations are those for which their {\em depth} (equivalently, their {\em disarray}) is minimal with respect to {\em length} and {\em reflection length}.
To give a characterization of shallow permutations, Berman and Tenner~\cite{Berman_Tenner_2022} introduced the notion of {\em arrow patterns}. Arrow patterns consist of vincular patterns together with a collection of arrows between some pairs of values. Their fairly complicated definition is designed to simultaneously capture some information from a permutation $\pi$ and from $\Phi(\pi)$, where $\Phi$ is Foata's {\em fundamental bijection}~\cite{foata} (see also \cite[Sec.~1.3]{EC1}). 
After characterizing shallow permutations in terms of avoidance of arrow patterns, Berman and Tenner also show that a permutation $\pi$ is shallow if and only if $\Phi(\pi)$ avoids three vincular patterns.
Here we give a new characterization of shallow permutations as those that cycle-avoid precisely the patterns from equation~\eqref{eq:3patterns}. The connection between graphic positroids and shallow permutations came as a surprise to us. Recent papers expanding on the work of \cite{Berman_Tenner_2022} include~\cite{archer-geary-laudone}, which considers shallow permutations that avoid (in the classical sense) a pattern of size~$3$, and~\cite{archer-laudone}, which initiates a systematic study of arrow avoidance.

Shallow permutations have also been studied from a topological perspective.
It was shown by Woo~\cite{woo} that shallow permutations coincide with {\em unlinked} permutations, defined by Cornwell and McNew~\cite{cornwell2022unknotted} as those whose cycle diagram, when interpreted as a topological link, corresponds to an unlink. Cornwell and McNew also studied {\em unknotted} cycles, which are cyclic permutations whose cycle diagram corresponds to the unknot. They enumerated these sets of permutations, using bijections to rooted signed binary trees. Our work provides characterizations of both unlinked permutations and unknotted cycles in terms of cycle-avoidance of small sets of patterns. We use our characterization to obtain a more direct derivation of the equation satisfied by the generating function for unlinked permutations.

Finally, we introduce a generalization of the notion of cycle-containment where, as in the definition of vincular patterns, one can require certain elements 
to be adjacent in an occurrence of the pattern in the permutation. Since cycle-containment is defined in terms of cycle notation, adjacent elements are those that appear next to each other in the same cycle. 
We use this generalization to simplify recent work of Laudone~\cite{laudone}, which was motivated by a 2007 question of Stanley about determining the number of cyclic permutations that avoid a pattern of size $3$. Laudone uses arrow patterns to give a characterization of $321$-avoiding cyclic permutations as those whose image under the fundamental bijection $\Phi$ avoids five vincular patterns and starts with the largest entry. He deduces that the number of $321$-avoiding cycles of size $n$ is equal to the number of permutations of size $n-1$ that avoid six vincular patterns. 
We show that our generalization of cycle-avoidance yields a more succinct characterization of $321$-avoiding cycles as those permutations that cycle-avoid three vincular patterns.

The last part of the paper is devoted to enumerative questions about permutations that cycle-avoid a pattern or a set of patterns. In addition to enumerating shallow (equivalently, unlinked) permutations and graphic positroids as described above, we develop some general tools that allow us to find exponential or ordinary generating functions for permutations that cycle-avoid some patterns of size $3$ and~$4$.  We recover classical sequences including Catalan, Motzkin, Schr\"oder, Fibonacci, Bell and Stirling (of both first and second kinds) numbers.

The paper is structured as follows. In Section~\ref{sec:definitions} we introduce the main definitions of the paper: the notions of cycle-containment and cycle-avoidance, as well as the vincular generalization. 
In Section~\ref{sec:characterization} we show that several classes of permutations that have appeared in the literature can be characterized in terms of cycle-avoidance.
In Sections~\ref{sec:enumeration}, \ref{sec:single} and~\ref{sec:sets} we enumerate permutations that cycle-avoid some specific patterns and sets of patterns, including shallow permutations and the class of decorated permutations that is in bijection with graphic positroids.

\section{Definitions}
\label{sec:definitions}

In this section we define the notions of cycle-containment and cycle-avoidance. We use $\S_n$ to denote the set of permutations of $[n]:=\{1,2,\dots,n\}$, and $\C_n$ to denote the subset of those that consist of one cycle, often called {\em cyclic permutations}.
Recall that a permutation $\pi\in\S_n$ can be written in one-line notation as a sequence $\pi(1)\pi(2)\dots\pi(n)$, and also in cycle notation as a product of disjoint cycles. For example $\pi=4251736=(1,4)(2)(3,5,7,6)$. We will use parentheses and commas only in the cycle notation, to distinguish it from the one-line notation. We write $|\pi|=n$ if $\pi\in\S_n$, and let $\cyc(\pi)$ denote the number of disjoint cycles in $\pi$.

\subsection{Cycle-avoidance}
\label{sec:cycle-avoidance}

Let $I$ be a set of $k$ positive integers, and let $\pi$ be a permutation of $I$. We will write permutations in cycle notation, i.e., as products of disjoint cycles. 
Note that there are multiple ways to write the same permutation in cycle notation, since the cycles can be listed in any order, and each cycle can start with any of its elements. For example, for $I=\{2,3,4,5,7,9\}$, we have $\pi=(4,7)(3,9,2)(5)=(9,2,3)(5)(7,4)$.

The {\em cycle-standardization} of $\pi$ is the permutation $\st_c(\pi)\in\S_k$ obtained by writing $\pi$ in cycle notation, and then replacing the smallest entry in the cycle notation with $1$, the second smallest with $2$, and so on. For example, if $I=\{2,3,4,5,7,9\}$ and $\pi=(4,7)(3,9,2)(5)$, then $\st_c(\pi)=(3,5)(2,6,1)(4)$.
Note that this definition does not depend on how the cycles of $\pi$ are written.

For any $i\in I$, removing $i$ from the cycle notation of $\pi$ yields a permutation of $I\setminus\{i\}$.
Specifically, if $i$ was a fixed point of $\pi$, then the cycle $(i)$ is removed; otherwise, the other entries of the cycle containing $i$ are kept in the same order. For example, 
removing $9$ from $\pi=(4,7)(3,9,2)(5)$ yields the permutation $(4,7)(3,2)(5)$, and removing $5$ from this permutation yields $(4,7)(3,2)$. Again, this definition does not depend on how the cycles of $\pi$ are written.

Let us now define a new notion of pattern containment on permutations, which we call {\em cycle-containment}.

\begin{definition}\label{def:cycle-containment} A permutation $\pi\in\S_n$ {\em cycle-contains} another permutation $\sigma\in\S_k$ if it is possible to remove some elements from the cycle notation
of $\pi$ to obtain a permutation whose cycle-standardization is $\sigma$.
If $\pi$ does not cycle-contain $\sigma$, we say that $\pi$ {\em cycle-avoids} $\sigma$.
\end{definition}

This definition trivially generalizes by allowing $\pi$ to be a permutation of any set of positive integers.

\begin{example}
The permutation $\pi=(3,5)(2,6,1)(4)$ cycle-contains $\sigma=(1,2)(3,4)$ because removing $4$ and $6$ from $\pi$ yields
$\pi'=(3,5)(2,1)$, and $\st_c(\pi')=(3,4)(2,1)=\sigma$.
On the other hand, $\pi$ cycle-avoids $(1,3)(2,4)$, and it also cycle-avoids $(1,3,2)$. 
\end{example}

If $\st_c(\pi')=\sigma$, where $\pi'$ is obtained by removing some elements from the cycle notation of $\pi$, we call $\pi'$ a {\em cycle-occurrence}
of $\sigma$ in $\pi$.

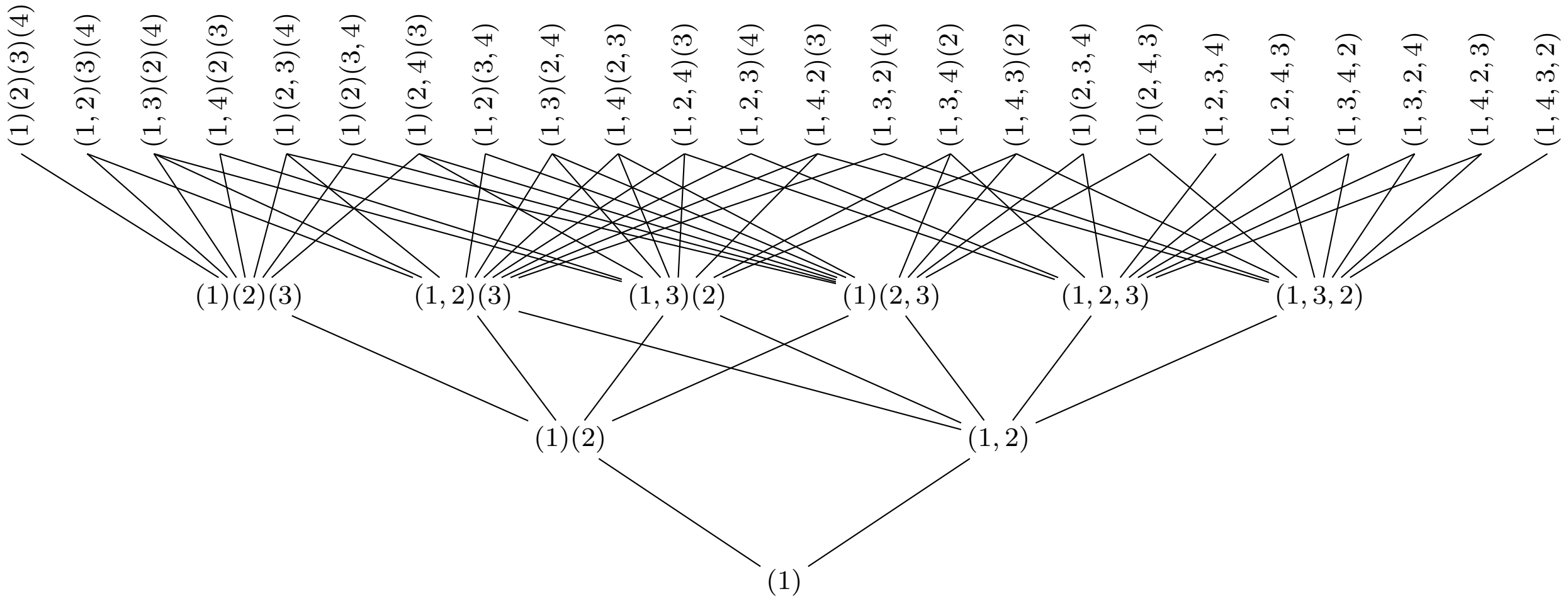
\begin{figure}[htb]
\centering
\begin{tikzpicture}[x=4.5mm, y=15mm, every node/.style={font=\scriptsize, inner sep=1.5pt}]
  \node[rotate=90, anchor=west] (n4a) at (-17.82,3) {$(1)(2)(3)(4)$};
  \node[rotate=90, anchor=west] (n4b) at (-16.28,3) {$(1,2)(3)(4)$};
  \node[rotate=90, anchor=west] (n4c) at (-14.72,3) {$(1,3)(2)(4)$};
  \node[rotate=90, anchor=west] (n4d) at (-13.18,3) {$(1,4)(2)(3)$};
  \node[rotate=90, anchor=west] (n4e) at (-11.62,3) {$(1)(2,3)(4)$};
  \node[rotate=90, anchor=west] (n4f) at (-10.08,3) {$(1)(2)(3,4)$};
  \node[rotate=90, anchor=west] (n4g) at (-8.53,3) {$(1)(2,4)(3)$};
  \node[rotate=90, anchor=west] (n4h) at (-6.98,3) {$(1,2)(3,4)$};
  \node[rotate=90, anchor=west] (n4i) at (-5.42,3) {$(1,3)(2,4)$};
  \node[rotate=90, anchor=west] (n4j) at (-3.88,3) {$(1,4)(2,3)$};
  \node[rotate=90, anchor=west] (n4k) at (-2.33,3) {$(1,2,4)(3)$};
  \node[rotate=90, anchor=west] (n4l) at (-0.78,3) {$(1,2,3)(4)$};
  \node[rotate=90, anchor=west] (n4m) at (0.78,3) {$(1,4,2)(3)$};
  \node[rotate=90, anchor=west] (n4n) at (2.33,3) {$(1,3,2)(4)$};
  \node[rotate=90, anchor=west] (n4o) at (3.88,3) {$(1,3,4)(2)$};
  \node[rotate=90, anchor=west] (n4p) at (5.42,3) {$(1,4,3)(2)$};
  \node[rotate=90, anchor=west] (n4q) at (6.98,3) {$(1)(2,3,4)$};
  \node[rotate=90, anchor=west] (n4r) at (8.53,3) {$(1)(2,4,3)$};
  \node[rotate=90, anchor=west] (n4s) at (10.08,3) {$(1,2,3,4)$};
  \node[rotate=90, anchor=west] (n4t) at (11.62,3) {$(1,2,4,3)$};
  \node[rotate=90, anchor=west] (n4u) at (13.18,3) {$(1,3,4,2)$};
  \node[rotate=90, anchor=west] (n4v) at (14.72,3) {$(1,3,2,4)$};
  \node[rotate=90, anchor=west] (n4w) at (16.28,3) {$(1,4,2,3)$};
  \node[rotate=90, anchor=west] (n4x) at (17.82,3) {$(1,4,3,2)$};

  \node (n3a) at (-12.50,2) {$(1)(2)(3)$};
  \node (n3b) at (-7.50,2) {$(1,2)(3)$};
  \node (n3c) at (-2.50,2) {$(1,3)(2)$};
  \node (n3d) at (2.50,2) {$(1)(2,3)$};
  \node (n3e) at (7.50,2) {$(1,2,3)$};
  \node (n3f) at (12.50,2) {$(1,3,2)$};

  \node (n2a) at (-5.00,1) {$(1)(2)$};
  \node (n2b) at (5.00,1) {$(1,2)$};
  \node (n1a) at (0.00,0) {$(1)$};

  \draw (n1a) -- (n2a);
  \draw (n1a) -- (n2b);
  \draw (n2a) -- (n3a);
  \draw (n2a) -- (n3b);
  \draw (n2a) -- (n3c);
  \draw (n2a) -- (n3d);
  \draw (n2b) -- (n3b);
  \draw (n2b) -- (n3c);
  \draw (n2b) -- (n3d);
  \draw (n2b) -- (n3e);
  \draw (n2b) -- (n3f);
  \draw (n3a) -- (n4a.west);
  \draw (n3a) -- (n4f.west);
  \draw (n3a) -- (n4e.west);
  \draw (n3a) -- (n4g.west);
  \draw (n3a) -- (n4b.west);
  \draw (n3a) -- (n4c.west);
  \draw (n3a) -- (n4d.west);
  \draw (n3b) -- (n4e.west);
  \draw (n3b) -- (n4b.west);
  \draw (n3b) -- (n4h.west);
  \draw (n3b) -- (n4l.west);
  \draw (n3b) -- (n4k.west);
  \draw (n3b) -- (n4n.west);
  \draw (n3b) -- (n4c.west);
  \draw (n3b) -- (n4i.west);
  \draw (n3b) -- (n4m.west);
  \draw (n3b) -- (n4j.west);
  \draw (n3c) -- (n4g.west);
  \draw (n3c) -- (n4k.west);
  \draw (n3c) -- (n4c.west);
  \draw (n3c) -- (n4o.west);
  \draw (n3c) -- (n4i.west);
  \draw (n3c) -- (n4m.west);
  \draw (n3c) -- (n4p.west);
  \draw (n3c) -- (n4d.west);
  \draw (n3c) -- (n4j.west);
  \draw (n3d) -- (n4f.west);
  \draw (n3d) -- (n4e.west);
  \draw (n3d) -- (n4q.west);
  \draw (n3d) -- (n4r.west);
  \draw (n3d) -- (n4g.west);
  \draw (n3d) -- (n4h.west);
  \draw (n3d) -- (n4o.west);
  \draw (n3d) -- (n4i.west);
  \draw (n3d) -- (n4p.west);
  \draw (n3d) -- (n4j.west);
  \draw (n3e) -- (n4q.west);
  \draw (n3e) -- (n4l.west);
  \draw (n3e) -- (n4s.west);
  \draw (n3e) -- (n4t.west);
  \draw (n3e) -- (n4k.west);
  \draw (n3e) -- (n4u.west);
  \draw (n3e) -- (n4o.west);
  \draw (n3e) -- (n4v.west);
  \draw (n3e) -- (n4w.west);
  \draw (n3f) -- (n4r.west);
  \draw (n3f) -- (n4t.west);
  \draw (n3f) -- (n4n.west);
  \draw (n3f) -- (n4u.west);
  \draw (n3f) -- (n4v.west);
  \draw (n3f) -- (n4x.west);
  \draw (n3f) -- (n4m.west);
  \draw (n3f) -- (n4p.west);
  \draw (n3f) -- (n4w.west);
\end{tikzpicture}
\caption{The bottom four levels of the poset of permutations ordered by cycle-containment.}
\label{fig:poset}
\end{figure}

Using Definition~\ref{def:cycle-containment}, one can consider the poset of all permutations in $\bigcup_{n\ge1}\S_n$ ordered by cycle-containment. The Hasse diagram of the bottom four levels of this poset is drawn in Figure~\ref{fig:poset}.

\subsection{Vincular cycle-avoidance}
\label{sec:vincular}

In analogy to the notion of vincular patterns, next we give a generalization of our definition of cycle-avoidance where one can require certain entries of an occurrence to be adjacent. Note that, in cycle notation, adjacent elements are those that appear next to each other in the same cycle.
Let $\sigma\in\S_k$ and let $A\subseteq[k]$. We think of $A$ as the set of entries in the cycle notation of $\sigma$ that are required to be adjacent to the next entry in the cycle. 

Formally, we say that $\pi\in\S_n$ {\em cycle-contains} the vincular pattern $(\sigma,A)$ if it is possible to remove some elements from the cycle notation of $\pi$ to obtain a permutation $\pi'$ whose cycle-standardization is $\sigma$ and such that the following property holds for every $i\in A$:
if $\sigma(i)=j$ and $a_i$ and $a_j$ are the $i$th and $j$th smallest entries of $\pi'$ (that is, the ones that standardize to $i$ and $j$), respectively, then $\pi(a_i)=a_j$. We call $\pi'$ a {\em cycle-occurrence} of the vincular pattern $\sigma$ in $\pi$.
We will often emulate the usual notation for vincular patterns by using underbrackets connecting each $i\in A$ with $\sigma(i)$, to indicate which entries have to be adjacent in an occurrence. If the rightmost entry in the cycle belongs to $A$, we will either rotate the cycle to prevent this from happening, or extend the underbacket to go under the closing parenthesis.

\begin{example}
    Let $\pi=(4,6)(3,7,5,2)(1)$ and $\sigma=(1,2)(3,4)$.
    Then $\pi$ cycle-contains the vincular pattern $(\sigma,\{1\})=(\ubrack{1,2})(3,4)$ because $\pi'=(4,6)(3,2)$ satisfies $\st_c(\pi')=(3,4)(2,1)=\sigma$, and additionally, the entries that standardize to $1$ and $\sigma(1)=2$ are $2$ and $\pi(2)=3$, respectively. Similarly, $\pi$ also cycle-contains the vincular pattern $((1,2,3),\{1,2\})=(\ubrack{1,2,3})$.
    On the other hand, $\pi$ cycle-avoids the vincular patterns $(\sigma,\{2\})=(1,\ubrack{2)}(3,4)=(\ubrack{2,1})(3,4)$ and $((1,2,3),\{2,3\})=(\ubrack{2,3,1})$.
\end{example}

Some permutation statistics can be described in terms of counts of cycle-occurrences of patterns.
For example, the number of cycle-occurrences of the vincular pattern $(\ubrack{1,2})$ in a permutation $\pi$ equals the number of excedances of $\pi$, i.e., entries such that $\pi(i)>i$. Similarly, the number of cycle-occurrences of $(\ubrack{2,1})$ is the number of deficiencies, i.e., entries such that $\pi(i)<i$. The number of fixed points of $\pi$ can be expressed as the number of cycle-occurrences of the vincular pattern $((1),\{1\})=(\ubrack{1)}$. We will give more interesting examples in Proposition~\ref{prop:D_as_occurrence_count} and~\ref{prop:I_as_occurrence_count}.

\subsection{Classical avoidance}\label{sec:classical-patterns}

For comparison, we recall the classical notion of pattern avoidance, which we will use in a few places. 

\begin{definition}\label{def:classical-patterns}
    A sequence of distinct positive integers $a_1a_2\dots a_n$ {\em contains} another sequence of distinct positive integers $b_1b_2\dots b_k$ if there exist indices $i_1<i_2<\dots<i_k$ such that the subsequence $a_{i_1}a_{i_2}\dots a_{i_k}$ is order-isomorphic to $b_1b_2\dots b_k$, meaning that the entries are in the same relative order. Such a subsequence is called an {\em occurrence}. If there is no such subsequence, we say that $a_1a_2\dots a_n$ {\em avoids} $b_1b_2\dots b_k$. 

    A permutation $\pi\in\S_n$ contains (resp.\ avoids) another permutation $\sigma\in\S_k$ if the sequence $\pi(1)\pi(2)\dots\pi(n)$ contains (resp.\ avoids) the sequence $\sigma(1)\sigma(2)\dots\sigma(k)$.
\end{definition}

This notion was generalized in~\cite{generalized} to allow the requirement that some adjacent entries of the pattern appear in adjacent positions in an occurrence. 
A {\em vincular pattern} is a permutation in which adjacent symbols may be
bonded together. A permutation $\pi$ contains a vincular pattern if the one-line notation of $\pi$ has an occurrence where, in addition to the entries having the required relative order, the bonded entries appear consecutively in $\pi$. Following~\cite{Berman_Tenner_2022}, we indicate the bonds with underbrackets.

We use the notation $\Av_n(\sigma)$ for the set of permutations in $\S_n$ that avoid a classical or vincular pattern $\sigma$, and define $\Av_n(\Sigma)$ analogously for sets of patterns.

\section{Using cycle-avoidance to characterize permutations}
\label{sec:characterization}

\subsection{Positroids}

Our original motivation for the definition of cycle-avoidance comes from the study of posi\-troids. 
Positroids are ordered matroids that can be realized by a real matrix all of whose maximal minors are nonnegative; equivalently, ordered matroids whose disjoint circuit-cocircuit pairs are noncrossing \cite[Thm.\ 5.1,5.2]{ardila2017positively}. Postnikov introduced positroids in his study of the totally nonnegative Grassmannian~\cite{postnikov2006total}. He constructed a map from the set of ordered matroids to the set of decorated permutations, and showed that it is a bijection when restricted to the set of positroids \cite[Lem.\ 16.2, 16.3]{postnikov2006total}. 

A \emph{decorated permutation} of $[n]$ is a pair $\pi^: = (\pi,\col)$ consisting of a permutation $\pi\in\S_n$ and a function $\col: \{\text{fixed points of } \pi\} \to \{-1,1\}$, that we can think of as a coloring of the fixed points with two colors.
Given an ordered matroid $M$ on $[n]$, we denote the decorated permutation associated to $M$ by $\pi^:_M = (\pi_M, \col_M)$. We can formulate Postnikov's result as follows.

\begin{theorem}[{\cite[Thm.\ 17.1]{postnikov2006total}}] \label{thm:postnikov-bijection}
    The map $P\mapsto\pi^:_P$ is a bijection between the set of positroids on $[n]$ and the set of decorated permutations of $[n]$.
\end{theorem}

A surprising amount of structural information of a positroid $P$ is captured by the disjoint cycle notation of the corresponding decorated permutation $\pi^:_P$. In particular, certain matroid minors in $P$ can be detected from patterns in the cycle notation of $\pi^:_P$. 
We say that a decorated permutation $\pi^: = (\pi,\col)$ cycle-avoids a pattern $\sigma\in\S_k$ if $\pi$ cycle-avoids $\sigma$.

In a companion paper~\cite{EQR-positroids}, we use cycle-avoidance in the associated decorated permutations in order to characterize several families of positroids. We summarize some of the main results below, and we refer the reader to~\cite{EQR-positroids} for more details. We will use these characterizations in Section~\ref{sec:sets} in order to obtain formulas for some classes of positroids by enumerating the corresponding decorated permutations.

A positroid is {\em graphic} if its bases correspond to the maximal forests of some edge-ordered graph. 
The next result characterizes graphic positroids in terms of cycle-avoidance.

\begin{theorem}[\cite{EQR-positroids}] \label{thm:graphic-pattern}
Let $P$ be a positroid with associated decorated permutation $\pi^:_P = (\pi_P,\col_P)$. Then, $P$ is graphic if and only if $\pi_P$ cycle-avoids
    \begin{equation*}
        \{(1,3)(2,4),(1,3,5,2,4),(1,4,2,5,3)\}.
    \end{equation*}
\end{theorem}

A related result from \cite{EQR-positroids} gives a bijection between a certain class of positroids and another set of permutations that cycle-avoid some patterns. Recall that a {\em circuit} of a matroid is a minimal dependent set. A \emph{direct sum} of two matroids is a matroid whose ground set is given by the disjoint union of the ground sets of its summands, and whose bases are given by unions of one basis from each matroid summand. 

\begin{corollary}[\cite{EQR-positroids}] \label{cor:sum_of_circuits}
The map $P\mapsto \pi_P$ (obtained by ignoring the coloring in the decorated permutation associated to $P$) is a bijection between positroids on $[n]$ that are a direct sum of circuits and permutations that cycle-avoid $\{(1,2,3),(1,3)(2,4)\}$.
\end{corollary}

A matroid is \emph{$2$-connected} if it cannot be expressed as a direct sum of matroids on nonempty ground sets;
equivalently, if every two elements lie in a common circuit. Every matroid decomposes uniquely as a direct sum of $2$-connected matroids, called its \emph{$2$-connected components}.

\begin{proposition}[\cite{EQR-positroids}] \label{prop:connected-components}
Let $P$ be a positroid with associated decorated permutation $\pi^:_P = (\pi_P,\col_P)$. Then, 
the number of $2$-connected components of $P$ equals $\cyc(\pi_P)$ if and only if $\pi_P$ cycle-avoids $(1,3)(2,4)$.
\end{proposition}

A positroid is {\em ternary} if it can be represented by a matrix with entries in $\mathbb{F}_3$. 
The following result characterizes such positroids in terms of cycle-avoidance.

\begin{theorem}[\cite{EQR-positroids}]  \label{thm:ternary}
     Let $P$ be a positroid with associated decorated permutation $\pi^:_P = (\pi_P,\col_P)$. Then $P$ is ternary if and only if $\pi_P$ cycle-avoids 
        \begin{align*}
        &\big\{ (1,3,5,2,4),(1,4,2,5,3),(1,3,5)(2,4,6),(1,5,3)(2,6,4),(1,3,6,4)(2,5),\\
        &\hspace{8pt} (1,4)(2,5,3,6),(1,4,2,5)(3,6),(1,4,6,3)(2,5),(1,4)(2,6,3,5),(1,5,2,4)(3,6) \big\}\\
        & \cup \big\{ (1,4)(3,6)\dots(2i-3,2i)(2i-1,2) : i\ge3 \big\} \\
        & \cup \big\{ (2i,3)(2,5)\dots(2i-4,2i-1)(2i-2,1) : i\ge3 \big\}.
    \end{align*}
\end{theorem}

\subsection{Shallow permutations and unlinked permutations}

The Diaconis--Graham inequality relates three permutation statistics that measure how far a permutation is from the identity. For $\pi\in\S_n$, we denote the number of \emph{inversions} of $\pi$ by
\begin{equation*}
    I(\pi) =  \card{\{ (i,j) : 1\le i < j \le n \text{ and } \pi(i) > \pi(j) \}}.
\end{equation*}
This is also the minimum number of adjacent transpositions whose product is $\pi$, sometimes called the {\em length} of $\pi$.
A second statistic is the {\em reflection length} of $\pi$, defined as the minimum number of transpositions whose product is $\pi$, and denoted by $T(\pi)$. It is a classical result of Cayley that $T(\pi) = |\pi| - \cyc(\pi)$. 
The third statistic is \emph{Spearman's disarray} of $\pi$, defined as
\begin{equation*}
    D(\pi) = \sum^n_{i=1} |\pi(i) - i|.
\end{equation*}

The Diaconis--Graham inequalities relate the statistics $T(\pi)$, $I(\pi)$, and $D(\pi)$ in the following way.

\begin{theorem}[{\cite[Thm.\ 2]{diaconis-graham}}]
\label{thm:DG}
For any permutation $\pi \in \S_n$,
    \begin{equation*}
        I(\pi) + T(\pi) \leq D(\pi) \leq 2I(\pi).
    \end{equation*}
\end{theorem}

Following \cite[Def.~2]{Berman_Tenner_2022}, we say that $\pi$ is \emph{shallow} if it satisfies equality in the lower bound of this inequality, that is, if $I(\pi) + T(\pi) = D(\pi)$.
To study these permutations, Berman and Tenner~\cite{Berman_Tenner_2022} introduced the notion of {\em arrow patterns}, which are essentially vincular patterns with additional restrictions encoded by a collection of arrows between some pairs of values --- the precise definition, which is quite technical, can be found in~\cite[Def.~17]{Berman_Tenner_2022}.
They expressed the three statistics from Theorem~\ref{thm:DG} in terms of occurrence counts of arrow patterns, and then used these expressions to characterize shallow permutations in terms of avoidance of certain arrow patterns. Then, in \cite[Thm.~23]{Berman_Tenner_2022}, they deduced another characterization of shallow permutations as those whose image under Foata's fundamental bijection $\Phi$ avoids three vincular patterns (which we recalled in Section~\ref{sec:classical-patterns}).

Let us recall the definition of Foata's fundamental bijection $\Phi$ (see \cite{foata} and \cite[Sec.~1.3]{EC1}). Given a permutation $\pi$, first write it in {\em standard cycle form}, which is the cycle notation where each cycle starts with its largest element, and the cycles are ordered in increasing order of these leading entries. Next, erase the parentheses to obtain the one-line notation of $\Phi(\pi)$. For example, if $\pi=4251736=(2)(4,1)(7,6,3,5)$, then $\Phi(\pi)=2417635$.

\begin{theorem}[{\cite[Thm.\ 23]{Berman_Tenner_2022}}] 
\label{thm:BT}
    A permutation $\pi$ is shallow if and only if its image, $\Phi(\pi)$, under the fundamental bijection avoids 
    \begin{equation}\label{eq:shallow-vincular-patterns}
    \{\ubrack{5}\ubrack{24}\ubrack{13},\ubrack{4}\ubrack{25}\ubrack{13},\ubrack{31}\ubrack{42}\}.
    \end{equation}
\end{theorem}

In Theorem~\ref{thm:shallow-pattern} below, we will give an arguably more natural characterization of shallow permutations in terms of cycle-avoidance of three patterns, which does not require vincular conditions nor the use of Foata's bijection.
The following lemma of Berman and Tenner will be useful in showing that our characterizations are equivalent.

\begin{lemma} [{\cite[Lem.\ 30]{Berman_Tenner_2022}}] \label{lem:3142-2413-pattern}
    A permutation $\pi$ avoids $\{3142,2413\}$ if and only if $\pi$ avoids $\{\ubrack{31}\ubrack{42},\allowbreak\ubrack{24}\ubrack{13}\}$.
\end{lemma}

\begin{theorem}\label{thm:shallow-pattern}
     A permutation $\pi$ is shallow if and only if $\pi$ cycle-avoids 
     \begin{equation}\label{eq:shallow-cycle-patterns}
     \{(1,3)(2,4),(1,3,5,2,4),(1,4,2,5,3)\}.
     \end{equation}
\end{theorem}

\begin{proof}
Using Theorem~\ref{thm:BT}, it is enough to show that $\pi$ cycle-avoids the patterns in equation~\eqref{eq:shallow-cycle-patterns}
if and only if $\Phi(\pi)$ avoids the patterns in equation~\eqref{eq:shallow-vincular-patterns}.
We will prove the contrapositive. 

Let us start by showing that if $\pi$ cycle-contains any of the patterns in equation~\eqref{eq:shallow-cycle-patterns}, then $\Phi(\pi)$ contains at least one of the patterns in equation~\eqref{eq:shallow-vincular-patterns}.

\begin{itemize}
        \item Suppose that $\pi$ cycle-contains $(1,3)(2,4)$. Let us argue that we can always take a cycle-occurrence of $(1,3)(2,4)$ where the elements playing the roles of 3 and 4 (which we refer to as the `3' and the `4') are the largest in their respective cycles.
This is clear for the `4', since we can replace it with the largest element in its cycle without changing the relative order of the entries in the occurrence. 
However, if we replace the `3' with the largest element in its cycle, it could happen that this new element is larger than the `4'. In this case, the old `3' and the largest element in its cycle, together with the `2' and the `4', form an occurrence of $(2,4)(1,3)=(1,3)(2,4)$ where the new `3' and the `4' are the largest in their cycles.
Similarly, we can assume that the `1' is the smallest element in its cycle.

We can write the standard cycle form of $\pi$ as
\[ \pi =\dots (\underbrace{a_1}_{`3\textrm'},a_2,\dots,\underbrace{a_i}_{`1\textrm'},\dots,a_r) \dots (\underbrace{b_1}_{`4\textrm'},b_2,\dots,\underbrace{b_j}_{`2\textrm'},\dots,b_s) \dots 
\]
where $a_1$ is the `3', $a_i$ is the `1', $b_1$ is the `4' and $b_j$ is the `2'.
In particular, we have $a_i<b_j<a_1<b_1$, and $a_i$ is the smallest element in its cycle.

Let $q\in\{2,3,\dots,j\}$ be the smallest index such that $a_i<b_q<a_1$ (which must exist because $j$ has this property). Since $b_{q-1}$ is not in this interval by construction, either $b_{q-1}>a_1$ or $b_{q-1}<a_i$. We treat these cases separately.

Suppose first that $b_{q-1}>a_1$, and let $t\in\{2,3,\dots,i\}$ be the smallest index such that $a_t<b_q$. Then, the subsequence $a_{t-1}a_tb_{q-1}b_q$ is an occurrence of $\ubrack{31}\ubrack{42}$ in $\Phi(\pi)$, since $a_t<b_q<a_{t-1}\le a_1<b_{q-1}$.

Suppose now that $b_{q-1}<a_i$, which implies that $q-1\neq1$. Consider two cases depending on the relative order of  $a_r$ (the last element of the cycle) and $b_q$.

\begin{itemize} \item If $a_r<b_q$, let $b'_1$ be the first element of the cycle immediately to the right of $(a_1,\dots,a_r)$ in the standard cycle form of $\pi$ (this could be $b_1$ if there are no other cycles in between). We claim that, in this case, $a_1a_rb'_1b_{q-1}b_q$ is an occurrence of $\ubrack{4}\ubrack{25}\ubrack{13}$ in $\Phi(\pi)$. Indeed, we have
$b_{q-1}<a_i\le a_r<b_q<a_1<b'_1$.

\item If $a_r>b_q$, let $k\in\{i,i+1,\dots,r-1\}$ be the largest index such that $a_k<b_q$ (which must exist because $i$ has this property). Then 
$a_1a_{k}a_{k+1}b_{q-1}b_q$ is an occurrence of $\ubrack{5}\ubrack{24}\ubrack{13}$ in $\Phi(\pi)$. Indeed, we have
$b_{q-1}<a_i\le a_k<b_q<a_{k+1}<a_1$.
\end{itemize}

\item Suppose that $\pi$ cycle-contains $(1,3,5,2,4)$. 
Let $(a_1,a_2,\dots,a_r)$ be the cycle of $\pi$ where this pattern appears, written so that $a_1$ is the largest element of the cycle.
Then the sequence $a_1a_2\dots a_r$ must contain one of the patterns 
        \begin{equation*}
            \{13524,35241,52413,24135,41352\},
        \end{equation*}
hence one of the patterns $2413$ or $3142$, and by Lemma~\ref{lem:3142-2413-pattern}, also one of the patterns $\ubrack{31}\ubrack{42}$ or $\ubrack{24}\ubrack{13}$.
 If $a_1a_2\dots a_r$ contains $\ubrack{31}\ubrack{42}$, then so does $\Phi(\pi)$. And if $a_1a_2\dots a_r$ contains $\ubrack{24}\ubrack{13}$, then it must also contain $\ubrack{5}\ubrack{24}\ubrack{13}$ (since $a_1$ is the largest element in the sequence), hence so does $\Phi(\pi)$.

\item Suppose that $\pi$ cycle-contains $(1,4,2,5,3)$.
Let $(a_1,a_2,\dots,a_r)$ be the cycle of $\pi$ where this pattern appears, written so that $a_1$ is the largest element of the cycle.
Then the sequence $a_1a_2\dots a_r$ must contain one of the patterns 
        \begin{equation*}
            \{14253,42531,25314,53142,31425\},
        \end{equation*}
 hence one of the patterns $2413$ or $3142$. The rest of the argument proceeds as in the previous case.
\end{itemize}

For the converse, we will show that if $\Phi(\pi)$ contains any of the patterns in equation~\eqref{eq:shallow-vincular-patterns}, then 
$\pi$ cycle-contains at least one of the patterns in equation~\eqref{eq:shallow-cycle-patterns}.
Recall that the initial elements of the cycles of $\pi$ are the left-to-right maxima of $\Phi(\pi)$. In particular, if $ab$ are adjacent in $\Phi(\pi)$ and $b$ is not a left-to-right maximum, we must have $\pi(a)=b$.
\begin{itemize}
    \item Suppose that $\Phi(\pi)$ contains $\ubrack{31}\ubrack{42}$, and consider an occurrence of this pattern. If the elements playing the role of `3' and `4' in the occurrence are in the same cycle of $\pi$, then, by including the initial element of this cycle, we see that $\pi$ cycle-contains $(5,3,1,4,2) = (1,4,2,5,3)$. 
    If these elements are in different cycles of $\pi$, then $\pi$ cycle-contains $(3,1)(4,2) = (1,3)(2,4)$.

    \item Suppose that $\Phi(\pi)$ contains $\ubrack{5}\ubrack{24}\ubrack{13}$, and take an occurrence of this pattern. If the elements playing the role of `2' and `1' are in the same cycle of $\pi$, then, by including the initial element of this cycle, we see that $\pi$ cycle-contains $(5,2,4,1,3) = (1,3,5,2,4)$. If these elements are in different cycles of $\pi$, then $\pi$ cycle-contains $(2,4)(1,3) = (1,3)(2,4)$.
    
    \item Suppose that $\Phi(\pi)$ contains $\ubrack{4}\ubrack{25}\ubrack{13}$, and take an occurrence of this pattern. If the elements playing the role of `2' and `1' are in the same cycle of $\pi$, again, by including the initial element of this cycle, $\pi$ cycle-contains $(5,2,4,1,3) = (1,3,5,2,4)$. If these elements are in different cycles of $\pi$, then the initial element of the cycle containing the `2' is at least as large as the `4', and so $\pi$ cycle-contains $(4,2)(1,3) = (1,3)(2,4)$. \qedhere
    \end{itemize}
\end{proof}

In~\cite{cornwell2022unknotted}, Cornwell and McNew interpreted cycle diagrams (see \cite{Xclass,elizalde2017continued}) of permutations as topological links, and studied how the topological properties of these links relate to the properties of the underlying permutation. Specifically, they gave characterizations of permutations that correspond to an unlink (which they called {\em unlinked permutations}), and cyclic permutations that correspond to the unknot (which they called {\em unknotted cycles}). Soon after, Woo~\cite{woo} showed that unlinked permutations are the same as shallow permutations. 
By combining this result with Theorems~\ref{thm:graphic-pattern}, \ref{thm:BT} and~\ref{thm:shallow-pattern}, we obtain the following equivalences.

\begin{corollary}
Let $\pi\in\S_n$, and let $P$ be a positroid with associated decorated permutation $\pi^:_P = (\pi,\col)$. The following are equivalent:
    \begin{enumerate}[label=(\roman*)]
        \item $P$ is graphic,
        \item $\pi$ is shallow,
        \item $\pi$ is unlinked,
        \item $\pi$ cycle-avoids $\{(1,3)(2,4),(1,3,5,2,4),(1,4,2,5,3)\}$,
        \item $\Phi(\pi)$ avoids $\{\ubrack{5}\ubrack{24}\ubrack{13},\ubrack{4}\ubrack{25}\ubrack{13},\ubrack{31}\ubrack{42}\}$.
    \end{enumerate}
\end{corollary}

Using Theorem~\ref{thm:shallow-pattern}, and the fact that a permutation is cyclic if and only if it cycle-avoids $(1)(2)$, we deduce the following characterization.

\begin{corollary}\label{cor:shallow-cycle}
    A permutation $\pi$ is a shallow cyclic permutation (equivalently, an unknotted cycle) if and only if $\pi$ cycle-avoids $\{(1)(2),(1,3,5,2,4),(1,4,2,5,3)\}$.
\end{corollary}

Similarly, using that a permutation is an involution if and only if it cycle-avoids $(1,2,3)$ and $(1,3,2)$, we deduce the following.

\begin{corollary}\label{cor:shallow-involution}
    A permutation $\pi$ is a shallow involution if and only if $\pi$ cycle-avoids $\{(1,3)(2,4),\allowbreak(1,2,3),(1,3,2)\}$.
\end{corollary}

\subsection{Edelman's unimodal permutations}\label{sec:unimodal}

In this section we consider permutations that satisfy equality in both the upper and lower bounds of the Diaconis--Graham inequality (Theorem~\ref{thm:DG}). These are permutations $\pi\in\S_n$ such that $T(\pi)=I(\pi)$. In \cite[Thm.~3.1]{edelman1987inversions}, Edelman characterized these permutations as those whose cycle supports are intervals (that is, sets of consecutive integers), and where each cycle, when written with its smallest element first, is of the form $(a_1,a_2,\dots,a_r)$ where $a_1a_2\dots a_r$ is a unimodal sequence, meaning that $a_1<a_2<\dots<a_m>a_{m+1}>\dots>a_r$ for some $1\le m\le r$. He called these {\em unimodal permutations}. We will use Edelman's terminology in this paper, but it is worth noting that, in the literature, the term unimodal permutation often refers to a permutation whose one-line notation is unimodal.
A cycle $(a_1,a_2,\dots,a_r)$ that, when written with its smallest element first, satisfies $a_1<a_2<\dots<a_m>a_{m+1}>\dots>a_r$ for some $m$ will be called a unimodal cycle.

Petersen and Tenner showed in \cite[Thm.~1.4]{petersen-tenner} that $T(\pi)=I(\pi)$ if and only if $D(\pi)/2=T(\pi)$, and characterized permutations satisfying this equality as those that avoid the (classical) patterns $321$ and $3412$. These had been called {\em Boolean permutations} by Tenner~\cite{tenner}, referring to the type of principal order ideals that they determine in the Bruhat order.

Here we give a new characterization of such permutations in terms of cycle-avoidance.

\begin{theorem} \label{thm:unimod-pattern}
    A permutation $\pi$ is unimodal if and only if $\pi$ cycle-avoids 
    \begin{equation*}
        \{(1,3)(2),(1,3,2,4),(1,4,2,3)\}.
    \end{equation*}
\end{theorem}

Before proving this result, we state a lemma that will be useful later.

\begin{lemma}\label{lem:cycles-to-sequences}
For any two cyclic permutations $\pi=(1,a_2,\dots,a_n)\in\C_{n}$ and $\sigma=(1,b_2,\dots,b_k)\in\C_k$, we have that
$\pi$ cycle-avoids $\sigma$ if and only if $a_2\dots a_n$ avoids 
$$\{b_2\dots b_k,\ b_3\dots b_k1b_2,\ \dots,\ b_k1b_2\dots b_{k-1}\}.$$
\end{lemma}

\begin{proof}
We have the following equivalences:
\begin{gather*}
    (1,a_2,\dots,a_n) \text{ cycle-avoids } (1,b_2,\dots,b_k) \\
    \Updownarrow \\
    1a_2\dots a_n \text{ avoids } \{1b_2\dots b_k,\ b_2\dots b_k1,\ b_3\dots b_k1b_2,\ \dots,\ b_k1b_2\dots b_{k-1}\} \\
    \Updownarrow \\
    a_2\dots a_n \text{ avoids } \{b_2\dots b_k,\ b_2\dots b_k1,\ b_3\dots b_k1b_2,\ \dots,\ b_k1b_2\dots b_{k-1}\}
    \\
    \Updownarrow \\
    a_2\dots a_n \text{ avoids } \{b_2\dots b_k,\ b_3\dots b_k1b_2,\ \dots,\ b_k1b_2\dots b_{k-1}\}.
\end{gather*}

The first equivalence follows by definition of cycle-avoidance. For the second equivalence, note that 
$1a_2\dots a_n$ contains $1b_2\dots b_k$ if and only if $a_2\dots a_n$ contains $b_2\dots b_k$, whereas for the rotations that do not start with $1$, we have that $1a_2\dots a_n$ contains $b_i\dots b_k1b_2\dots b_{i-1}$ (where $2\le i\le k$) if and only if $a_2\dots a_n$ does as well. The final equivalence simply removes the redundant pattern $b_2\dots b_k1$, which contains $b_2\dots b_k$.
\end{proof}

\begin{lemma}\label{lem:unimodal-cycles}
A cyclic permutation $\pi$ cycle-avoids $(1,3,2,4)$ and $(1,4,2,3)$ if and only if it is a unimodal cycle.
\end{lemma}

\begin{proof}
    By Lemma~\ref{lem:cycles-to-sequences}, $\pi=(1,a_2,\dots,a_n)$ cycle-avoids $(1,3,2,4)$ and $(1,4,2,3)$ if and only if the sequence $a_2\dots a_n$ avoids $\{324,2413,4132\}$ and $\{423,2314,3142\}$. But avoiding these six patterns is equivalent to avoiding $\{213,312\}$, which happens if and only if $a_2<\dots<a_m>a_{m+1}>\dots>a_n$ for some $m$.
\end{proof}

\begin{proof}[Proof of Theorem~\ref{thm:unimod-pattern}]
Permutations that cycle-avoid $(1,3)(2)$ are those where there do not exist $i<j<k$ such that $i,k$ belong to one cycle and $j$ belongs to another. This is equivalent to requiring the elements of each of the cycles to form an interval. On the other hand, by Lemma~\ref{lem:unimodal-cycles}, permutations that cycle-avoid $(1,3,2,4)$ and $(1,4,2,3)$ are those whose cycles are all unimodal. Combining the two conditions, we get permutations whose cycle supports are intervals and whose cycles are unimodal, which are unimodal permutations  by definition.
\end{proof}

Combining Theorem~\ref{thm:unimod-pattern} with the results from~\cite{edelman1987inversions,petersen-tenner}, we obtain the following equivalences.

\begin{corollary}
Let $\pi\in\S_n$. The following are equivalent:
\begin{enumerate}[label=(\roman*)]
    \item $I(\pi) = T(\pi)$,
    \item $D(\pi)/2=T(\pi)$,
    \item $\pi$ is unimodal,
    \item $\pi$ avoids $321$ and $3412$,
    \item $\pi$ cycle-avoids $(1,3)(2)$, $(1,3,2,4)$ and $(1,4,2,3)$.
\end{enumerate}
\end{corollary}

\subsection{$321$-avoiding permutations}

As shown in \cite[Thm.~1.4]{petersen-tenner}, the permutations that satisfy equality in the upper bound of the Diaconis--Graham inequality (Theorem~\ref{thm:DG}) are precisely those that avoid the pattern $321$, in the classical sense from Definition~\ref{def:classical-patterns}.

To dig into the interplay between classical avoidance and cycle-avoidance, next we show that it is also possible to give a (more complicated) description of these permutations in terms of cycle-avoidance, using the vincular generalization from Section~\ref{sec:vincular}.
We denote the vincular pattern $((1,3)(2),\{2\})$ by $(1,3)(\ubrack{2)}$, and note that, in a cycle-occurrence of this pattern in $\pi$, the element playing the role of $2$ has to be a fixed point of $\pi$.

\begin{theorem}\label{thm:321}
    A permutation $\pi$ avoids $321$ if and only if $\pi$ cycle-avoids 
    $$\{(\ubrack{1,4},\ubrack{2,3}), (\ubrack{3,2},\ubrack{4,1}),
    (\ubrack{1,4})(\ubrack{2,3}), (\ubrack{3,2})(\ubrack{4,1}),
    (1,3)(\ubrack{2)}\}.
    $$
\end{theorem}

Recall that an entry $\pi(i)$ is an {\em excedance} of $\pi$ if $\pi(i)>i$, and it is a {\em non-excedance} otherwise. A {\em deficiency} is an entry $\pi(i)$ such that $\pi(i)<i$.
It is well known (see e.g.\ \cite[Lem.~4.1]{elizalde2017continued}) that a permutation is $321$-avoiding if and only if both its excedances and its non-excedances form increasing subsequences.

\begin{proof}[Proof of Theorem~\ref{thm:321}]
    The subsequence of excedances of a permutation $\pi$ is increasing if and only if there exist no indices $i<j$ such that $\pi(i)$ and $\pi(j)$ are excedances (i.e., $\pi(i)>i$ and $\pi(j)>j$) and $\pi(i)>\pi(j)$; equivalently, $i<j<\pi(j)<\pi(i)$. Writing the cycles containing these entries as $(i,\pi(i),\dots,j,\pi(j),\dots)$ or $(i,\pi(i),\dots)(j,\pi(j),\dots)$ (depending on whether they are in the same cycle), the condition on these four elements states that they form a cycle-occurrence of $(\ubrack{1,4},\ubrack{2,3})$ or $(\ubrack{1,4})(\ubrack{2,3})$, respectively.
    Thus, $\pi$ has increasing excedances if and only if it cycle-avoids $(\ubrack{1,4},\ubrack{2,3})$ and $(\ubrack{1,4})(\ubrack{2,3})$.

    Similarly, the subsequence of deficiencies of $\pi$ is increasing if and only if there exist no indices $i<j$ such that $\pi(i)$ and $\pi(j)$ are deficiencies (i.e., $\pi(i)<i$ and $\pi(j)<j$) and $\pi(i)>\pi(j)$; equivalently, $\pi(j)<\pi(i)<i<j$. The condition on these four elements states that they form a cycle-occurrence of $(\ubrack{3,2},\ubrack{4,1})$ or $(\ubrack{3,2})(\ubrack{4,1})$.
    Thus, $\pi$ has increasing deficiencies if and only if it cycle-avoids $(\ubrack{3,2},\ubrack{4,1})$ and $(\ubrack{3,2})(\ubrack{4,1})$.

    However, to ensure that the subsequence of non-excedances (i.e., deficiencies and fixed points) of $\pi$ is increasing, we have to require that there do not exist indices $i<j$ such that $\pi(i)$ is a fixed point and $\pi(j)$ is a deficiency with $\pi(j)<i$.
    Writing the cycles containing these entries as $(i)(j,\pi(j),\dots)$, this requirement is equivalent to $\pi$ cycle-avoiding $(\ubrack{2)}(\ubrack{3,1})$, which in turn is equivalent to $\pi$ cycle-avoiding $(\ubrack{2)}(3,1)=(1,3)(\ubrack{2)}$. Indeed, in a cycle-occurrence of $(\ubrack{2)}(3,1)$, reading the elements of the cycle from the `3' to the `1', there must be some jump from an element larger than the `2' to an element smaller than the `2', producing a cycle-occurrence of $(\ubrack{2)}(\ubrack{3,1})$.
    We deduce that $\pi$ has increasing non-excedances if and only if it cycle-avoids $(\ubrack{3,2},\ubrack{4,1})$, $(\ubrack{3,2})(\ubrack{4,1})$ and $(1,3)(\ubrack{2)}$.
\end{proof}

\begin{remark}
    As a consequence of the above results, we now have two different characterizations of permutations that satisfy equality in both the upper and lower bound of the Diaconis--Graham inequality in terms of cycle-avoidance. By \cite[Thm.~3.1]{edelman1987inversions}, these are Edelman's unimodal permutations, which we have characterized in Theorem~\ref{thm:unimod-pattern} as permutations that cycle-avoid $$\{(1,3)(2),(1,3,2,4),(1,4,2,3)\}.$$
    On the other hand, permutations that satisfy $I(\pi)+T(\pi)=D(\pi)$ are shallow permutations (by definition), and permutations that satisfy $D(\pi)=2I(\pi)$ are $321$-avoiding permutations (by \cite[Thm.~1.4]{petersen-tenner}). By combining Theorems~\ref{thm:shallow-pattern} and~\ref{thm:321}, we can describe shallow $321$-avoiding permutations as those that cycle-avoid
$$\{(1,3)(2,4),(1,3,5,2,4),(1,4,2,5,3),(\ubrack{1,4},\ubrack{2,3}), (\ubrack{3,2},\ubrack{4,1}),
    (\ubrack{1,4})(\ubrack{2,3}), (\ubrack{3,2})(\ubrack{4,1}),
    (1,3)(\ubrack{2)}\}.
$$
\end{remark}

In \cite[Thm.~15]{Berman_Tenner_2022}, the statistic $D(\pi)$ is expressed as the sum of the number of occurrences of three vincular patterns in $\Phi(\pi)$. We can similarly express it in terms of cycle-occurrence counts directly on~$\pi$. For any pattern $\sigma$, we denote by $[\sigma]_c(\pi)$ the number of cycle-occurrences of $\sigma$ in $\pi$.

\begin{proposition}\label{prop:D_as_occurrence_count}
    For any permutation $\pi$,
    $$D(\pi)=2\left([(\ubrack{1,2})]_c+[(\ubrack{1,3},2)]_c+[(\ubrack{1,3})(2)]_c\right)(\pi).$$
\end{proposition}    

\begin{proof}
    We have $D(\pi)/2=\sum_{\pi(i)>i} (\pi(i)-i)$. This statistic, which is called the {\em depth} of $\pi$ in~\cite{petersen-tenner}, can be interpreted as the number of pairs $(i,j)$ such that $i<j\le \pi(i)$. Pairs $(i,j)$ for which $i<j=\pi(i)$ (which correspond to excedances) are cycle-occurrences of $(\ubrack{1,2})$ in $\pi$. Pairs $(i,j)$ for which $i<j<\pi(i)$ are cycle-occurrence of either $(\ubrack{1,3},2)$ or $(\ubrack{1,3})(2)$, depending on whether $j$ is in the same cycle as $i$ and $\pi(i)$ or in a different cycle.
\end{proof}

It is also possible to express the number of inversions of $\pi$ as a sum of cycle-occurrence counts of $19$ vincular patterns.

\begin{proposition}\label{prop:I_as_occurrence_count}
    For any permutation $\pi$,
    \begin{align*} I(\pi) &= \bigl( [(\ubrack{1,2)}]_c + [(\ubrack{1,3,2})]_c + [(\ubrack{2,3,1})]_c + [(\ubrack{2,1,3})]_c + [(\ubrack{3,1,2})]_c +
    [(\ubrack{1,3})(\ubrack{2)}]_c +[(\ubrack{3,1})(\ubrack{2)}]_c \\
    &\hspace{7pt} +
    [(\ubrack{1,4},\ubrack{2,3})]_c + [(\ubrack{1,4})(\ubrack{2,3})]_c + [(\ubrack{1,4},\ubrack{3,2})]_c + [(\ubrack{1,4})(\ubrack{3,2})]_c + [(\ubrack{1,3},\ubrack{4,2})]_c + [(\ubrack{1,3})(\ubrack{4,2})]_c \\
    &\hspace{7pt} + [(\ubrack{2,4},\ubrack{3,1})]_c + [(\ubrack{2,4})(\ubrack{3,1})]_c + [(\ubrack{2,3},\ubrack{4,1})]_c + [(\ubrack{2,3})(\ubrack{4,1})]_c + [(\ubrack{3,2},\ubrack{4,1})]_c + [(\ubrack{3,2})(\ubrack{4,1})]_c \bigr)(\pi).
    \end{align*}
\end{proposition}

\begin{proof}
    An inversion of $\pi$ is a pair $(i,j)$ such that $i<j$ and $\pi(i)>\pi(j)$. Table~\ref{tab:inversions} lists each possible relative order of the values $i,j,\pi(i),\pi(j)$ subject to these constraints, including those where some of these four values coincide. Inversions having each given relative order correspond to cycle-occurrences of a vincular pattern, or sometimes two if there is a choice of whether the pairs $i,\pi(i)$ and $j,\pi(j)$ are in the same cycle or in different cycles. For example, inversions where
    $i<\pi(j)<j=\pi(i)$ correspond to cycle-occurrences of the pattern $(\ubrack{1,3,2})$, whereas
    inversions where $i<j<\pi(j)<\pi(i)$ correspond to cycle-occurrences of the patterns $(\ubrack{1,4},\ubrack{2,3})$ and $(\ubrack{1,4})(\ubrack{2,3})$.
    Adding up the number of cycle-occurrences of each of the possible patterns, we get the number of inversions of the permutation.
\end{proof}

\begin{table}[htb]
    $$
    \begin{array}{c|c||c|c}
    \text{relative order} &  \text{pattern} & \text{relative order} &  \text{patterns} \\ \hline 
    i=\pi(j)<j=\pi(i)   &  (\ubrack{1,2)} & i<j<\pi(j)<\pi(i) & (\ubrack{1,4},\ubrack{2,3}),(\ubrack{1,4})(\ubrack{2,3}) \\
    i<\pi(j)<j=\pi(i)  & (\ubrack{1,3,2}) & i<\pi(j)<j<\pi(i) & (\ubrack{1,4},\ubrack{3,2}),(\ubrack{1,4})(\ubrack{3,2}) \\
    \pi(j)<i<j=\pi(i)  & (\ubrack{2,3,1}) & i<\pi(j)<\pi(i)<j & (\ubrack{1,3},\ubrack{4,2}),(\ubrack{1,3})(\ubrack{4,2}) \\
    i=\pi(j)<j<\pi(i)  & (\ubrack{2,1,3}) & \pi(j)<i<j<\pi(i) & (\ubrack{2,4},\ubrack{3,1}),(\ubrack{2,4})(\ubrack{3,1}) \\
    i=\pi(j)<\pi(i)<j  & (\ubrack{3,1,2}) & \pi(j)<i<\pi(i)<j & (\ubrack{2,3},\ubrack{4,1}),(\ubrack{2,3})(\ubrack{4,1})\\
    i<j=\pi(j)<\pi(i)  & (\ubrack{1,3})(\ubrack{2)} & \pi(j)<\pi(i)<i<j & (\ubrack{3,2},\ubrack{4,1}),(\ubrack{3,2})(\ubrack{4,1})\\
    \pi(j)<i=\pi(i)<j  & (\ubrack{3,1})(\ubrack{2)} 
    \end{array}
    $$
    \caption{The possible relative orders of $i,j,\pi(i),\pi(j)$ satisfying $i<j$ and $\pi(i)>\pi(j)$, and the corresponding patterns.}
    \label{tab:inversions}
\end{table}

\subsection{$321$-avoiding cycles}

The enumeration of cyclic permutations that avoid a classical pattern is a notoriously difficult problem in general. In the case of avoidance of $\sigma\in\S_3$, the question was posed by Richard Stanley in 2007, but little progress has been made since then. Some enumeration formulas for cyclic permutations avoiding pairs of patterns appear in \cite{archer-elizalde,bona-cory}.
Intuitively, the difficulty of this problem stems from the fact that it combines a property of the one-line notation of the permutation (namely, avoiding a pattern) with a property of its cycle structure.

Motivated by this problem, Laudone~\cite{laudone} used Berman and Tenner's arrow patterns to give the following characterization of cyclic permutations that avoid the classical pattern $321$.
The notation $\ubrack{1}$ at the beginning or at the end of a pattern means that we require the corresponding entry in an occurrence to be the first or the last entry of the permutation.

\begin{theorem}[{\cite[Thm.\ 3.1, Cor.\ 3.2]{laudone}}]
A permutation $\pi\in\S_n$ is a $321$-avoiding cyclic permutation if and only if $\Phi(\pi)$ starts with $n$ and avoids 
\[
\{\ubrack{32}\ubrack{41},\ubrack{14}\ubrack{23},\ubrack{41}\ubrack{32},\ubrack{23}\ubrack{14},\ubrack{23}\ubrack{1}\}.
\]
In addition, the number of $321$-avoiding cyclic permutations in $\S_n$ equals
\[
\card{\Av_{n-1}(\ubrack{32}\ubrack{41},\ubrack{14}\ubrack{23},\ubrack{41}\ubrack{32},\ubrack{23}\ubrack{14},\ubrack{23}\ubrack{1},\ubrack{1}{\ubrack{32}})}.
\]
\end{theorem}

In this section we will use our vincular generalization of cycle-avoidance from Section~\ref{sec:vincular} to give an arguably simpler characterization of $321$-avoiding cyclic permutations.

\begin{theorem}
    A permutation $\pi$ is a $321$-avoiding cyclic permutation if and only if it cycle-avoids $$\{(1)(2),(\ubrack{1,4},\ubrack{2,3}),(\ubrack{3,2},\ubrack{4,1})\}.$$
\end{theorem}

\begin{proof}
    A permutation $\pi$ cycle-avoids $(1)(2)$ if and only if it is a cyclic permutation. Recall that Theorem~\ref{thm:321} gives a characterization of $321$-avoiding permutations as those that cycle-avoid a set of vincular patterns. When restricting to cyclic permutations $\pi$, the condition for $\pi$ to be $321$-avoiding is that it cycle-avoids the cyclic patterns in this set, namely, 
    $(\ubrack{1,4},\ubrack{2,3})$ and $(\ubrack{3,2},\ubrack{4,1})$.
\end{proof}

The argument in the proof of Theorem~\ref{thm:321} can also be used to describe cyclic permutations whose excedances are increasing. It was shown in \cite[Thm.~4.3]{elizalde2017continued} that such permutations are counted by the Bell numbers $B_{n-1}$.

\begin{corollary}
    A permutation $\pi$ is a cyclic permutation with increasing excedances if and only if $\pi$ cycle-avoids $\{(1)(2),(\ubrack{1,4},\ubrack{2,3})\}$.
\end{corollary}

\section{Enumeration}
\label{sec:enumeration}

In the rest of the paper we will enumerate permutations that cycle-avoid some patterns or sets of patterns.
We consider cycle-avoidance in the sense of Definition~\ref{def:cycle-containment}, and not the vincular version introduced in Section~\ref{sec:vincular}. We develop some general tools, and focus on cases where these tools can be applied or where cycle-avoidance describes interesting sets of permutations, such as those characterizing classes of positroids. 
This is not meant to be a systematic study. Instead, we hope that our initial results will motivate the reader to study cycle-avoidance of other patterns.

\subsection{Generating functions and cycle-Wilf equivalence}
\label{sec:cycW}

For a pattern $\sigma$, let $\cAv_n(\sigma)$ be the set of permutations in $\S_n$ that cycle-avoid $\sigma$, 
let $\cAv(\sigma)=\bigcup_{n\ge0}\cAv_n(\sigma)$, and let $\cav_n(\sigma)=\card{\cAv_n(\sigma)}$. We denote by
\begin{equation}\label{eq:F&E}
F_\sigma(z)=\sum_{n\ge0}\cav_n(\sigma) z^n \quad \text{and} \quad E_\sigma(z)=\sum_{n\ge0}\cav_n(\sigma)\frac{z^n}{n!} 
\end{equation}
the corresponding ordinary and exponential generating functions, respectively. 

\begin{definition}\label{def:cycW}
    Two patterns $\sigma$ and $\tau$ are {\em cycle-Wilf equivalent}, denoted by $\sigma\cycW\tau$, if $F_\sigma(z)=F_\tau(z)$ (equivalently, $E_\sigma(z)=E_\tau(z)$).
\end{definition}

The next lemma describes cycle-Wilf equivalences that arise from trivial symmetries of the permutations.
The {\em reverse-complement} of $\pi=\pi(1)\pi(2)\dots\pi(n)$ is the permutation whose one-line notation is $\pi^{rc}=(n+1-\pi(n))\dots(n+1-\pi(2))(n+1-\pi(1))$. 

\begin{lemma}\label{lem:cycW}
    Let $\pi\in\S_n$ and $\sigma\in\S_k$. The following statements are equivalent:
    \begin{itemize}
        \item $\pi$ cycle-avoids $\sigma$,
        \item $\pi^{-1}$ cycle-avoids $\sigma^{-1}$,
        \item $\pi^{rc}$ cycle-avoids $\sigma^{rc}$.
    \end{itemize}
Thus, the patterns $\sigma,\sigma^{-1},\sigma^{rc},(\sigma^{rc})^{-1}$ are all cycle-Wilf equivalent.
\end{lemma}

\begin{proof}
By Definition~\ref{def:cycle-containment}, $\pi$ cycle-avoids $\sigma$ if and only if the same holds for the permutations obtained by reversing each cycle in the cycle notations of $\pi$ and $\sigma$, respectively. Since $\pi(i)=j$ if and only if $\pi^{-1}(j)=i$, reversing each cycle in the cycle notation of a permutation yields the inverse permutation, so $\pi$ cycle-avoids $\sigma$ if and only if $\pi^{-1}$ cycle-avoids $\sigma^{-1}$. 

The definition of the reverse-complement permutation $\pi^{rc}$ can be restated as $\pi(i)=j$ if and only if $\pi^{rc}(n+1-i)=n+1-j$. Thus, $\pi^{rc}$ is the permutation whose cycle notation is obtained by replacing each entry $i$ with $n+1-i$ in the cycle notation of $\pi$. It follows from Definition~\ref{def:cycle-containment} that $\pi$ cycle-avoids $\sigma$ if and only if $\pi^{rc}$ cycle-avoids $\sigma^{rc}$. 
\end{proof}

The only cycle-Wilf equivalences among patterns of size up to $5$ are given by the symmetries in Lemma~\ref{lem:cycW}, as can be checked by computing the sequences $\cav_n(\sigma)$ for $n\le8$. Table~\ref{tab:size3} lists the $4$ equivalence classes for size~$3$, and Tables \ref{tab:size4-solved} and \ref{tab:size4-unsolved} list the $13$ equivalence classes for size~$4$. 
There are $45$ cycle-Wilf equivalence classes for patterns of size $5$. 

On the other hand, if we extend Definition~\ref{def:cycW} to sets of patterns, then there are many cycle-Wilf equivalences between sets, already for patterns of size 3 and 4, that are not explained by inverse and reverse-complement symmetries.
Some examples will be given in equations~\eqref{eq:cycW-size3}, \eqref{eq:cycW-size4} and~\eqref{eq:cycW-3patterns}, while other equivalences, such as
$\{(1,2,3,4),(1,2,4,3)\}\cycW \{(1,2,3,4),(1,3,2,4)\}$
and
$\{(1,2,3,4),(1,4,2,3)\}\cycW \{(1,2,4,3),(1,3,2,4)\}$, will follow from the work in~\cite{domagalski}.

We will also consider bivariate generating functions with an additional variable $t$ that marks the number of disjoint cycles in the permutation. Specifically, we let 
$$F_\sigma(t,z)=\sum_{\pi\in\cAv(\sigma)} t^{\cyc(\pi)}z^{|\pi|} \quad \text{and} \quad E_\sigma(t,z)=\sum_{\pi\in\cAv(\sigma)} t^{\cyc(\pi)}\frac{z^{|\pi|}}{|\pi|!}.$$ 

More generally, if $\Sigma$ is a set of permutations, we denote by $\cAv_n(\Sigma)$ the set of permutations in $\S_n$ that cycle-avoid every $\sigma\in\Sigma$, and extend the other definitions analogously.

Let us warm up with two easy cases that involve Stirling numbers. 

\begin{lemma}\label{lem:identity}
Let $k\ge1$ and let $\sigma=(1)(2)\dots(k)$. We have
$$\cav_n(\sigma)=\sum_{i=1}^{k-1} c(n,i)$$
for $n\ge1$, where $c(n,i)$ is a Stirling number of the first kind, and
$$E_\sigma(t,z)= \sum_{i=0}^{k-1} \frac{\left(-\log(1-z)\right)^i t^i}{i!}.$$
\end{lemma}

\begin{proof}
    Permutations that cycle-avoid $\sigma$ are those with at most $k-1$ cycles, so they are counted by the stated sum of Stirling numbers of the first kind. The exponential generating function for cyclic permutations is 
    $$\sum_{n\ge1}(n-1)!\frac{z^n}{n!}=-\log(1-z),$$
    and so the exponential generating function for permutations having exactly $i$ cycles is $\frac{\left(-\log(1-z)\right)^i}{i!}$.
\end{proof}

\begin{lemma}
Let $k\ge1$ and let $\Sigma=\{(1,2,3),(1)(2)\dots(k)\}$. We have
$$\cav_n(\Sigma)=\sum_{i=1}^{k-1}S(n,i)$$
for $n\ge1$, where $S(n,i)$ is a Stirling number of the second kind, and 
$$E_\Sigma(t,z)= \sum_{i=0}^{k-1} \frac{(e^z-1)^i t^i}{i!}.$$
\end{lemma}

\begin{proof}
A permutation cycle-avoids $(1,2,3)$ if and only if each cycle can be written as a decreasing sequence.
Thus, permutations in $\cAv(\Sigma)$ are those with at most $k-1$ cycles, and where each cycle is decreasing. Such permutations are in bijection with set partitions with at most $k-1$ blocks.
\end{proof}

In particular, we get 
\begin{align}\label{eq:powers_of_2}
\cav_n((1,2,3),(1)(2)(3))&=2^{n-1},\\
\label{eq:A007051} 
\cav_n((1,2,3),(1)(2)(3)(4))&=\frac{3^{n-1}+1}{2}
\end{align}
for $n\ge1$. The latter is sequence A007051 in~\cite{oeis}.

\subsection{Cyclic patterns}
\label{sec:cyclic}

We use the term {\em cyclic patterns} to refer to patterns that consist of one cycle. 
They have the convenient property that any cycle-occurrence of such a pattern in a permutation $\pi$ has to appear within one of the cycles of $\pi$.
The study of cyclic permutations that cycle-avoid a cyclic pattern is equivalent to the problem studied in \cite{callan,vella,domagalski} with a slightly different setup.
We will build on the results from these papers, most of them listed in \cite[Tab.\ 1]{domagalski}, to enumerate all permutations that cycle-avoid some cyclic patterns.

Given a cyclic pattern $\sigma$, denote by $\sc{\cav}_n(\sigma)$ the number of cyclic permutations in $\cAv_n(\sigma)$; in other words, $\sc{\cav}_n(\sigma)=\cav_n((1)(2),\sigma)$ for $n\ge1$.
In analogy to equation~\eqref{eq:F&E}, define the generating functions
\[
\sc{F}_\sigma(z)=\sum_{n\ge1}\sc{\cav}_n(\sigma) z^n \quad \text{and} \quad \sc{E}_\sigma(z)=\sum_{n\ge1}\sc{\cav}_n(\sigma)\frac{z^n}{n!}.
\]
We extend these definitions to any set $\Gamma$ of cyclic patterns. Note that, by definition, we have the equalities
$$F_{\Gamma\cup\{(1)(2)\}}(z)=1+\sc{F}_\Gamma(z) \quad\text{and}\quad E_{\Gamma\cup\{(1)(2)\}}(z)=1+\sc{E}_\Gamma(z),$$
where the constant term accounts for the empty permutation.

In cases where the number of cyclic permutations cycle-avoiding a cyclic pattern or a set of cyclic patterns is known,  the following straightforward lemma can be used to compute the number of all permutations that cycle-avoid the same patterns. 

\begin{lemma}\label{lem:sets-cycles}
Let $\Gamma$ be a set of cyclic patterns. Then $$E_\Gamma(t,z)=e^{t \sc{E}_\Gamma(z)}.$$ 
\end{lemma}

\begin{proof}
Since all the patterns in $\Gamma$ are cyclic, a permutation $\pi$ cycle-avoids $\Gamma$ if and only if so does each of the cycles of $\pi$. Thus, we can use the exponential formula for generating functions, since every permutation can be viewed as a set of disjoint cycles.
\end{proof}

Formulas for $\sc{\cav}_n(\Gamma)$ have been obtained in \cite{callan,domagalski} for several sets of cyclic patterns $\Gamma$. In Tables~\ref{tab:cyclic_permutations-single} and~\ref{tab:cyclic_permutations-multiple} we list the formulas from \cite{callan,domagalski} for $n$ large enough, along with the corresponding exponential and ordinary generating functions that can be easily deduced from these formulas and the values of $\sc{\cav}_n(\Gamma)$ for small $n$. These will be used in later sections.

\renewcommand{\arraystretch}{1.8}
\begin{table}[h]
    $$
    \begin{array}{c|c|c|c}
       \sigma  & \sc{\cav}_n(\sigma) & \sc{E}_\sigma(z) & \sc{F}_\sigma(z)  \\
       \hline\hline
       (1,2,3) & 1 & e^z-1 & \dfrac{z}{1-z} \\ \hline
(1,2,3,4)   	& 2^n - \binom{n}{3} - 2n + 1 &
e^{2 z}+\bigl(1-2 z-\dfrac{z^3}{6}\bigr) e^{z}-2 & \dfrac{z-5z^2+10z^3-9z^4+4z^5}{(1-z)^4(1-2z)}\\
\hline
(1,2,4,3)    & 2^{n-1}-n+1 & \dfrac{e^{2z}}{2}+(1-z)e^z-\dfrac{3}{2} & \dfrac{z(1-3z+3z^2)}{(1-z)^2(1-2z)}\\
\hline
(1,3,2,4)	& \Fib_{2n-3} & \twoline{e^{3z/2} \left(2\cosh\bigl(\frac{\sqrt{5}z}{2}\bigr)\right.\qquad\quad}{\qquad\quad\left.-\frac{4}{\sqrt{5}}\sinh\bigl(\frac{\sqrt{5}z}{2}\bigr)\right) - 2} & \dfrac{z(1 - 2z)}{1 - 3z + z^2}\\
    \end{array}
    $$
    \caption{Enumeration of cyclic permutations that cycle-avoid a single cyclic pattern of size $3$ or $4$. The formulas in the second column are taken from~\cite{callan}, and some require $n\ge2$. We list one representative from each cycle-Wilf equivalence class, and we use $\Fib_m$ to denote the $m$th Fibonacci number. In each case, $E_\sigma(t,z)=e^{t\sc{E}_\sigma(z)}$ by Lemma~\ref{lem:sets-cycles}.}
    \label{tab:cyclic_permutations-single}
\end{table}

\section{Cycle-avoiding one pattern}
\label{sec:single}

In this section we enumerate permutations that cycle-avoid a single pattern. We consider patterns of size $2$ and $3$, and some of size $4$.

\subsection{Patterns of size $2$ and $3$}
\label{sec:size2-3}

The pattern $(1,2)$ is only cycle-avoided by the identity permutation, so $\cav_n((1,2))=1$ for all~$n$. For the pattern $(1)(2)$, Lemma~\ref{lem:identity} gives $\cav_n((1)(2))=(n-1)!$ for $n\ge1$.
This simple case already reveals that, unlike the Stanley--Wilf bound for classical avoidance, there is no exponential upper bound on the number of permutations cycle-avoiding a given pattern. 

By using the symmetries from Lemma~\ref{lem:cycW}, patterns of size $3$ fall into $4$ cycle-Wilf equivalence classes.
These classes are listed in Table~\ref{tab:size3}, along with the formulas enumerating permutations that cycle-avoid a pattern from each class.

\renewcommand{\arraystretch}{2}
\begin{table}[htb]
    $$
    \begin{array}{c|c|l|c}
       \sigma  & \text{formula} & \cav_n(\Sigma) \text{ for }1\le n\le 9 & \text{OEIS~\cite{oeis}}
       \\ \hline\hline
       (1)(2)(3) & 
       \twoline{E_\sigma(z) =1-\log(1-z)\qquad}{\qquad+\dfrac{\left(\log(1-z)\right)^2}{2}}
       & 
       1, 2, 5, 17, 74, 394, 2484, 18108, 149904 &
       \text{A000774}
       \\ \hline
       (1,3)(2) &
       F_\sigma(z)=\dfrac{1}{1-\sum_{n\ge1}(n-1)!\,z^n} &
       1, 2, 5, 15, 54, 235, 1237, 7790, 57581 &
       \text{A051295}  
       \\ \hline
       \twoline{(1)(2,3)\cycW}{(1,2)(3)} & 
       \cav_n(\sigma) = 1 + \displaystyle\sum_{i=1}^{n-1} (n-i) i! & 
       1, 2, 5, 14, 47, 200, 1073, 6986, 53219 & 
       \text{A129867}
        \\ \hline
       \twoline{(1,2,3)\cycW}{(1,3,2)} &
       \cav_n(\sigma)=B_n  & 1, 2, 5, 15, 52, 203, 877, 4140, 21147  & \text{A000110}      
    \end{array}
    $$
    \caption{Enumeration of permutations that cycle-avoid a single  pattern of size $3$.}
    \label{tab:size3}
\end{table}

Let us go over each of the $4$ classes. The pattern $(1)(2)(3)$ was already treated in Lemma~\ref{lem:identity}.

Permutations that cycle-avoid $(1,2,3)$ are those for which each cycle can be written as a decreasing sequence, that is, $(a_1,\dots,a_r)$ with $a_1>\dots>a_r$. Such permutations are in bijection with set partitions, so $\cav_n((1,2,3))=B_n$, the $n$th Bell number.
One can also obtain the generating function $E_{(1,2,3)}(t,z)=e^{t(e^z-1)}$ by using 
Lemma~\ref{lem:sets-cycles}.

Permutations that cycle-avoid $(1,3)(2)$ are those for which the elements in each of its cycles form an interval. It follows that
    $$F_{(1,3)(2)}(t,z)=\frac{1}{1-t\,C(z)},$$
    where 
    \begin{equation}\label{eq:C}
    C(z)=\sum_{n\ge1}(n-1)!\,z^n
    \end{equation}
    is the ordinary generating function for cyclic permutations.

Permutations in $\cAv_n((1)(2,3))$ are, in addition to the identity $(1)(2)\dots(n)$, those that have exactly one cycle $\tau$ of size at least $2$, which consists of the elements $\{1,2,\dots,i,j\}$ for some $1\le i<j\le n$. For each $i$, there are $n-i$ choices for the value of $j$, and then $i!$ ways to arrange the elements $\{1,2,\dots,i,j\}$ as a cycle. It follows that
    \begin{equation}\label{eq:(1)(2,3)}
        \cav_n((1)(2,3)) = 1 + \sum_{i=1}^{n-1} (n-i) i!.
    \end{equation}

\subsection{Patterns of size $4$}

The $24$ patterns of size $4$ fall into $13$ cycle-Wilf equivalence classes. Five of them are listed in Table~\ref{tab:size4-solved}, along with formulas counting permutations that cycle-avoid them. The remaining classes are listed in Table~\ref{tab:size4-unsolved}; it may be doable to find formulas for some of these classes as well.

\begin{table}[htb]
    $$
    \begin{array}{c|c|l}
       \sigma  & E_\sigma(z) & \cav_n(\sigma) \text{ for }1\le n\le 9 
       \\
       \hline\hline
 (1)(2)(3)(4) & \displaystyle\sum_{i=0}^{3} \frac{\left(-\log(1-z)\right)^i}{i!} &  1, 2, 6, 23, 109, 619, 4108, 31240, 268028 \\ \hline 
(1,3)(2,4) &  
\twoline{\text{Implicit equation for $F_\sigma(z)$:}}{F_\sigma(z)=1+C\left(z F_\sigma(z)\right)}
& 1, 2, 6, 23, 105, 553, 3311, 22383, 170179 \\ \hline
\twoline{(1,3,2,4)\cycW}{(1,4,2,3)}	& \twoline{\exp\left(e^{3z/2} \Bigl(2\cosh\bigl(\frac{\sqrt{5}z}{2}\bigr)\right.\qquad\quad}{\quad\qquad\left.-\frac{4}{\sqrt{5}}\sinh\bigl(\frac{\sqrt{5}z}{2}\bigr)\Bigr) - 2\right)} & 1, 2, 6, 23, 104, 538, 3135, 20308, 144448 
\\ \hline
\twoline{(1,2,3,4)\cycW}{(1,4,3,2)} & \exp\left(e^{2 z}+\Bigl(1-2 z-\dfrac{z^3}{6}\Bigr) e^{z}-2\right) & 1, 2, 6, 23, 104, 537, 3119, 20132, 142665
\\  \hline
\twoline{(1,2,4,3)\cycW}{(1,3,4,2)} & \exp\left(\dfrac{e^{2z}}{2}+(1-z)e^z-\dfrac{3}{2}\right) & 1, 2, 6, 23, 103, 525, 3013, 19220, 134420 
    \end{array}
    $$
    \caption{Enumeration of permutations that cycle-avoid some single patterns of size~$4$. None of these sequences currently appears in~\cite{oeis}. For $\sigma=(1,3)(2,4)$, we give an implicit equation satisfied by the ordinary generating function $F_\sigma(z)$ rather than $E_\sigma(z)$.}
    \label{tab:size4-solved}
\end{table}

Let us explain how we obtain the formulas in Table~\ref{tab:size4-solved}.
The pattern $(1)(2)(3)(4)$ was already treated in Lemma~\ref{lem:identity}. 
Next we consider the pattern $(1,3)(2,4)$.

    \begin{proposition}\label{prop:(1,3)(2,4)}
        For $\sigma=(1,3)(2,4)$, the ordinary generating function $F_\sigma(t,z)$ with respect to the number of cycles satisfies the implicit equation
    \begin{equation}\label{eq:(1,3)(2,4)} F_\sigma(t,z)=1+t\,C\left(z F_\sigma(t,z)\right), \end{equation}
     where $C(z)$ is given by equation~\eqref{eq:C}. Additionally,
     $$\sum_{\pi\in\cAv_n(\sigma)} t^{\cyc(\pi)}=\frac{1}{n+1}\sum_{\substack{i_1+\dots+i_{n+1}=n\\ i_j\ge0 \ \forall j}}t^{\card{\{j:i_j>0\}}}\prod_{j=1}^{n+1}(i_j-1)!,$$
    with the convention $(-1)!:=1$.
    \end{proposition}

    \begin{proof}
    Permutations in $\cAv_n((1,3)(2,4))$ are precisely those whose cycle supports are noncrossing, that is, there do not exist elements $i_1<i_2<i_3<i_4$ such that $i_1,i_3$ are in one cycle of $\pi$ and $i_2,i_4$ are in another cycle. In other words, the cycle supports of $\pi$ form a noncrossing partition of $[n]$. 

    We can decompose permutations in $\cAv_n(\sigma)$ as follows. Suppose that the cycle containing $1$ has $j$ elements $1=i_1<i_2<\dots<i_j$. Then, for each $r\in[j]$, the elements $\{i_r+1,\dots,i_{r+1}-1\}$ (with the convention $i_{j+1}=n+1$) form a permutation that cycle-avoids $\sigma$. Thus, the ordinary generating function for permutations in $\cAv(\sigma)$ where the cycle containing $1$ has $j$ elements is $(j-1)!tz^jF_\sigma(t,z)^j$, where the $(j-1)!$ accounts for the number of ways to order the elements in this cycle. Summing over $j\ge1$ and adding $1$ for the empty permutation gives equation~\eqref{eq:(1,3)(2,4)}. 

    We can now use the Lagrange inversion formula to obtain a summation formula for the coefficient of $z^n$ in $F_\sigma(t,z)$. Multiplying equation~\eqref{eq:(1,3)(2,4)} by $z$ and letting $A(z)\coloneqq z F_\sigma(t,z)$ and $\Phi(u)\coloneqq 1+t\,C(u)$, we can rewrite this equation as $A(z)=z\,\Phi(A(z))$. Lagrange inversion then gives
    \begin{align*}
       \sum_{\pi\in\cAv_n(\sigma)} t^{\cyc(\pi)}&=[z^n]F_\sigma(t,z)=[z^{n+1}]A(z)=\frac{1}{n+1}[u^n]\Phi(u)^{n+1}\\ 
        &=\frac{1}{n+1}[u^n]\left(1+t\sum_{i\ge1}(i-1)!u^i\right)^{n+1},
    \end{align*}
    which equals the stated expression.
    \end{proof}
    
Equation~\eqref{eq:(1,3)(2,4)}, after setting $t=1$, can be used to efficiently generate terms of the sequence $\cav_n((1,3)(2,4))$. 

In Proposition~\ref{prop:connected-components}, we characterized positroids $P$ having exactly $\cyc(\pi_P)$ $2$-connected components as those that, via Postnikov's bijection from  Theorem~\ref{thm:postnikov-bijection}, correspond to decorated permutations that cycle-avoid $(1,3)(2,4)$. We can easily modify the proof of Proposition~\ref{prop:(1,3)(2,4)} to enumerate such decorated permutations, and hence the corresponding class of positroids.

\begin{proposition}\label{prop:(1,3)(2,4)decorated}
Let $D(t,z)$ be the ordinary generating function for decorated permutations on $[n]$ that cycle-avoid $\sigma=(1,3)(2,4)$, where $t$ marks the number of cycles. Then $D(t,z)$ satisfies the implicit equation
    \begin{equation}\label{eq:(1,3)(2,4)decorated} D(t,z)=1+tz D(t,z)+t\,C\left(z D(t,z)\right), \end{equation}
     where $C(z)$ is given by equation~\eqref{eq:C}. 
\end{proposition}

    \begin{proof}
    The proof is analogous to that of Proposition~\ref{prop:(1,3)(2,4)}.
    We decompose decorated permutations that cycle-avoid $(1,3)(2,4)$ by considering the cycle containing $1$.
    The only difference here is that if the cycle has one element (i.e., $1$ is a fixed point), then there are two choices for its color. This decomposition gives the equation
    \[
    D(t,z)=1+2tzD(t,z)+\sum_{j\ge2}(j-1)!tz^jD(t,z)^j
    =1+tz D(t,z)+t\,C\left(z D(t,z)\right).\qedhere
    \]
    \end{proof}

The first few coefficients of the series expansion of $D(1,z)$, which count decorated permutations on $[n]$ that cycle avoid $(1,3)(2,4)$, for $1\le n\le 14$, are
$$2, 5, 16, 64, 306, 1685, 10452, 72246, 553988, 4704262, 44170996
457400622, 5201682578, 64608703805.$$
This sequence does not currently appear in~\cite{oeis}.

Next we consider the three cycle-Wilf equivalence classes of cyclic patterns of size~$4$.

\begin{proposition}\label{prop:cyclic_patterns4} 
We have
\begin{align*}
    E_{(1,2,3,4)}(t,z)&= \exp\left(te^{2 z}+\Bigl(1-2 z-\frac{z^3}{6}\Bigr) t e^{z}-2t\right),\\
    E_{(1,2,4,3)}(t,z)&=\exp\left(\dfrac{te^{2z}}{2}+(1-z)te^z-\dfrac{3t}{2}\right),\\
    E_{(1,3,2,4)}(t,z)&=\exp\left(te^{3z/2} \Bigl(2\cosh\bigl(\frac{\sqrt{5}z}{2}\bigr)-\frac{4}{\sqrt{5}}\sinh\bigl(\frac{\sqrt{5}z}{2}\bigr)\Bigr) - 2t\right). 
\end{align*}

\end{proposition}

\begin{proof}
    The three formulas are obtained using Lemma~\ref{lem:sets-cycles} and the known expressions~\cite{callan} for $\sc{\cav}_n(\sigma)$, which we used to derive the generating functions $\sc{E}_\sigma(z)$ from Table~\ref{tab:cyclic_permutations-single}.
\end{proof}

\renewcommand{\arraystretch}{1.2}
\begin{table}[htb]
    $$
    \begin{array}{c|l}
    \sigma  & \cav_n(\Sigma) \text{ for }1\le n\le 9 
    \\ \hline
    (1,4)(2)(3) & 1, 2, 6, 23, 105, 558, 3422, 24047, 191973
    \\ \hline
    (1,2)(3)(4)\cycW(1)(2)(3,4) & 1, 2, 6, 23, 104, 545, 3316, 23321, 187316
    \\ \hline
    (1)(2,4)(3)\cycW(1,3)(2)(4) & 1, 2, 6, 23, 104, 544, 3286, 22861, 181728
    \\ \hline
    (1)(2,3)(4) & 1, 2, 6, 23,103,527,3115,21443,170397
    \\ \hline
    (1,4)(2,3) & 1, 2, 6, 23, 103, 525, 3035, 19959, 149463
    \\ \hline
    (1,2)(3,4) & 1,2,6,23,103,518,2946,19161,143209
    \\ \hline
    (1)(2,3,4)\cycW(1)(2,4,3)\cycW(1,2,3)(4)\cycW(1,3,2)(4)& 1, 2, 6, 23, 104, 531, 3004, 18728, 128884
    \\ \hline
    (1,2,4)(3)\cycW(1,3,4)(2)\cycW(1,4,2)(3)\cycW(1,4,3)(2)& 1, 2, 6, 23, 103, 518, 2882, 17681, 119977
    \end{array}
    $$
    \caption{Cycle-Wilf equivalence classes of patterns of size $4$ not listed in Table~\ref{tab:size4-solved}. None of these sequences currently appears in~\cite{oeis}.}
    \label{tab:size4-unsolved}
\end{table}

\section{Cycle-avoiding sets of patterns}
\label{sec:sets}

In this section we enumerate permutations that cycle-avoid sets of patterns. In Section~\ref{sec:cyclic-sets} we consider sets that consist of only cyclic patterns. 
In Section~\ref{sec:add(1,3)(2)or(1,3)(2,4)} we introduce some tools to deal with sets of cyclic patterns together with one of the patterns $(1,3)(2)$ or $(1,3)(2,4)$.
In Section~\ref{sec:shallow-enumeration} we use these tools to enumerate shallow permutations and other related sets, and we deduce a generating function for the number of graphic positroids. 
In Section~\ref{sec:other} we consider another set of patterns that relates to $abba$-free partitions, and in Section~\ref{sec:pairs_size3} we complete the enumeration for pairs of patterns of size~$3$.

\subsection{Sets of cyclic patterns}\label{sec:cyclic-sets}

\renewcommand{\arraystretch}{1.7}
\begin{table}[htb]
    $$
    \begin{array}{c|c|c|c}
       \Gamma  & \sc{\cAv}_n(\Gamma) & \sc{E}_\Gamma(z) & \sc{F}_\Gamma(z) \\
       \hline\hline
       \{(1,2,3),(1,3,2)\}	 & 0 &
z+\frac{z^2}{2} & z+z^2 \\ \hline
\{(1,2,3,4),(1,2,4,3)\}	& 2(n-2) & 2(z-2)e^z+4+3z+\frac{z^2}{2} & \dfrac{z(1-z+z^2+z^3)}{(1-z)^2} \\ \hline
\{(1,2,3,4),(1,4,2,3)\}	& 1+\binom{n-1}{2} & \left(\frac{z^2}{2}-z+2\right)e^z-2 & \dfrac{z(1-2z+2z^2)}{(1-z)^3}\\ \hline
\{(1,2,3,4),(1,4,3,2)\}	& 0 & z+\frac{z^2}{2}+\frac{z^3}{3}+\frac{z^4}{6}+\frac{z^5}{60} & \twoline{z+z^2+2z^3\quad}{\quad+4z^4+2z^5} \\ \hline
\{(1,2,4,3),(1,3,4,2)\}	& 4 & 4e^z-4-3z-\frac{3z^2}{2}-\frac{z^3}{3} & \dfrac{z(1+z^2+2z^3)}{1-z} \\ \hline
\{(1,3,2,4),(1,4,2,3)\}	& 2^{n-2} & \frac{e^{2z}-1}{4}+\frac{z}{2} & \dfrac{z(1-z)}{1-2z} \\ \hline
\{(1,2,3,4),(1,2,4,3),(1,3,2,4)\} &3 & 3e^z-3-2z-z^2-\frac{z^3}{6} & \dfrac{z(1+z^2+z^3)}{1-z} \\ \hline
\{(1,2,3,4),(1,2,4,3),(1,3,4,2)\} &2 & 2e^z-2-z-\frac{z^2}{2}+\frac{z^4}{24} & \dfrac{z(1+z^2+z^3-z^4)}{1-z}\\ \hline
\{(1,2,3,4),(1,2,4,3),(1,4,2,3)\} & n-1 & (z-1)e^z+1+z & \dfrac{z(1-z+z^2)}{(1-z)^2}\\ \hline
\{(1,2,3,4),(1,2,4,3),(1,4,3,2)\} &0  & z+\frac{z^2}{2}+\frac{z^3}{3}+\frac{z^4}{8} &	z+z^2+2z^3+3z^4 \\ \hline
\twoline{\{(1,2,3,4),(1,2,4,3),}{(1,3,2,4),(1,3,4,2)\}} & 1 & e^z-1+\frac{z^3}{6}+\frac{z^4}{24} & \dfrac{z(1+z^2-z^4)}{1-z}\\ \hline
\twoline{\{(1,2,3,4),(1,2,4,3),}{(1,3,2,4),(1,4,2,3)\}} & 2 & 2e^z-2-z-\frac{z^2}{2} & \dfrac{z(1+z^2)}{1-z} \\  \hline
\twoline{\{(1,2,3,4),(1,2,4,3),(1,3,2,4),}{(1,3,4,2),(1,4,2,3)\}} &1 & e^z-1+\frac{z^3}{6} & \dfrac{z(1+z^2-z^3)}{1-z}
    \end{array}
    $$
    \caption{Enumeration of cyclic permutations that cycle-avoid some sets of cyclic patterns. The formulas in the second column are taken from~\cite[Tab.~1]{domagalski}, and some require $n\ge6$. We list only one representative of each cycle-Wilf equivalence class.
    In each case, $E_\Gamma(t,z)=e^{t\sc{E}_\Gamma(z)}$ by Lemma~\ref{lem:sets-cycles}.}
    \label{tab:cyclic_permutations-multiple}
\end{table}

For each of the sets $\Gamma$ of cyclic patterns listed in Table~\ref{tab:cyclic_permutations-multiple} (and all the sets that are cycle-Wilf equivalent to them, as shown in \cite[Tab.~1]{domagalski}), Lemma~\ref{lem:sets-cycles} immediately gives a formula for the exponential generating function $E_\Gamma(t,z)=e^{t \sc{E}_\Gamma(z)}$.
For example, if $\Gamma=\{(1,2,3),(1,3,2)\}$, then $E_\Gamma(t,z)=e^{t(z+z^2/2)}$. This agrees with the fact that
$\cAv(\Gamma)$ is the set of all involutions.

As a slightly more complicated example, take $\Gamma=\{(1,3,2,4),(1,4,2,3)\}$, which appear in the sixth row of Table~\ref{tab:cyclic_permutations-multiple}. We know by Lemma~\ref{lem:unimodal-cycles} that cyclic permutations that cycle-avoid $\Gamma$ are unimodal cycles. Since the number of unimodal cycles of size $n$ is $2^{n-2}$ if $n\ge2$ and $1$ if $n=1$, their exponential generating function is 
$$\sc{E}_\Gamma(z)=z+\sum_{n\ge2}2^{n-2}\frac{z^n}{n!}=\frac{e^{2z}-1+2z}{4}.$$
Thus, by Lemma~\ref{lem:sets-cycles},
    $$E_\Gamma(t,z)=\exp\left(t \,\frac{e^{2z}+2z-1}{4}\right).$$

\subsection{Sets consisting of cyclic patterns and one of $(1,3)(2)$ or $(1,3)(2,4)$}
\label{sec:add(1,3)(2)or(1,3)(2,4)}

For sets $\Gamma$ of cyclic patterns where we can enumerate cyclic permutations that cycle-avoid $\Gamma$, the next two lemmas give the enumeration of all permutations that cycle-avoid $\Gamma$ plus another specific pattern. Unlike Lemma~\ref{lem:sets-cycles}, these lemmas use ordinary generating functions.

\begin{lemma}\label{lem:intervals-cycles}
Let $\Gamma$ be a set of cyclic patterns, and let $\Sigma=\Gamma\cup\{(1,3)(2)\}$. Then $$F_{\Sigma}(t,z)=\frac{1}{1-t \sc{F}_\Gamma(z)}.$$ 
\end{lemma}

\begin{proof}
Since all the patterns in $\Gamma$ are cyclic, a permutation cycle-avoids $\Sigma$ if and only if each cycle consists of consecutive elements (because of the pattern $(1,3)(2)$) and it cycle-avoids $\Gamma$.
Thus, permutations in $\cAv_n(\Sigma)$ are obtained by partitioning $[n]$ into intervals and then placing in each interval a cyclic permutation that cycle-avoids $\Gamma$.
\end{proof}

\begin{lemma}\label{lem:noncrossing-cycles}
Let $\Gamma$ be a set of cyclic patterns, and let $\Sigma=\Gamma\cup\{(1,3)(2,4)\}$. Then $F_{\Sigma}(t,z)$ satisfies the equation
$$F_{\Sigma}(t,z)=1+t\,\sc{F}_\Gamma\left(z F_{\Sigma}(t,z)\right).$$ 
\end{lemma}

\begin{proof}
    Since $\Gamma$ consists of cyclic patterns, permutations in $\cAv(\Sigma)$ are precisely those whose cycle supports are noncrossing (because of the pattern $(1,3)(2,4)$), and where each cycle cycle-avoids $\Gamma$.

    As in the proof of Proposition~\ref{prop:(1,3)(2,4)},
    we can decompose such permutations by considering the cycle containing $1$; suppose it has $j$ elements $1=i_1<i_2<\dots<i_j$. Then, for each $r\in[j]$, the elements $\{i_r+1,\dots,i_{r+1}-1\}$ (with the convention $i_{j+1}=n+1$) form a permutation that cycle-avoids $\Sigma$.
    The number of ways to place $\{i_1,i_2,\dots,i_j\}$ in a cycle that cycle-avoids $\Gamma$ is $\sc{\cav}_j(\Gamma)$.  
    Thus, the ordinary generating function for permutations in $\cAv(\Sigma)$ where the cycle containing $1$ has $j$ elements is $\sc{\cav}_j(\Gamma)tz^jF_{\Sigma}(t,z)^j$. Summing over $j\ge1$ and adding $1$ for the empty permutation gives the stated equation. 
\end{proof}

In Table~\ref{tab:cyclic_pattern_(1,3)(2)or(1,3)(2,4)}, we enumerate permutations that cycle-avoid sets of the form $\{\sigma,(1,3)(2)\}$ and $\{\sigma,(1,3)(2,4)\}$ where $\sigma$ is cyclic pattern of size $3$ or $4$. The generating functions are obtained by combining  Lemmas~\ref{lem:intervals-cycles} and~\ref{lem:noncrossing-cycles}  with the formulas from Table~\ref{tab:cyclic_permutations-single}.

\renewcommand{\arraystretch}{1.8}
\begin{table}[htb]
    $$
    \begin{array}{c|c|c}
       \sigma  & F_{\{\sigma,(1,3)(2)\}}(z) & \text{equation for }F=F_{\{\sigma,(1,3)(2,4)\}}(z) 
       \\
       \hline\hline
       (1,2,3) & \dfrac{1-z}{1-2z}
       & F=\dfrac{1-\sqrt{1-4z}}{2z}
       \\ \hline
        (1,2,3,4)  & \dfrac{(1-z)^4(1-2z)}{1-7z+19z^2-26z^3+18z^4-6z^5} & \twoline{2z^5F^6-z^4(9-2z)F^5+16z^3F^4-z^2(14+6z)F^3}{+z(6+9z)F^2-(1+5z)F+1=0} 
        \\  \hline
(1,2,4,3)  & \dfrac{(1-z)^2(1-2z)}{1-5z+8z^2-5z^3}  & \twoline{2z^3F^4-z^2(5-z)F^3}{+z(4+2z)F^2-(1+3z)F+1=0}
\\ \hline
(1,3,2,4)	& \dfrac{1- 3z + z^2}{(1 - z)(1-3z)} 
& z^2F^3-z(3-z)F^2+(1+2z)F-1=0 
    \end{array}
    $$
    \caption{Enumeration of permutations that cycle-avoid a cyclic pattern and one of $(1,3)(2)$ or $(1,3)(2,4)$.}
    \label{tab:cyclic_pattern_(1,3)(2)or(1,3)(2,4)}
\end{table}

Let us look at the first and the last rows of the table as examples. For $\sigma=(1,2,3)$, we have $\sc{F}_\sigma(z)=\frac{z}{1-z}$.
By Lemma~\ref{lem:intervals-cycles},
$$F_{\{\sigma,(1,3)(2)\}}(t,z)=\frac{1}{1-\frac{tz}{1-z}}=\frac{1-z}{1-(1+t)z}.$$
This can also be seen directly by noting that permutations in $\cAv_n((1,2,3),(1,3)(2))$ are in bijection with compositions of $n$. In particular, there are $2^{n-1}$ of them for $n\ge1$, and so, by comparing with equation~\eqref{eq:powers_of_2}, we get
\begin{equation}\label{eq:cycW-size3}\{(1,2,3),(1)(2)(3)\}\cycW\{(1,2,3),(1,3)(2)\}.\end{equation}

Letting $\Sigma=\{(1,2,3),(1,3)(2,4)\}$, Lemma~\ref{lem:noncrossing-cycles} gives the equation
$$F_{\Sigma}(t,z)=1+t\,\frac{zF_{\Sigma}(t,z)}{1-zF_{\Sigma}(t,z)}.$$
The solution
$$F_{\Sigma}(t,z)=\frac{1-(1-t)z-\sqrt{1-2(1+t)z+(1-t)^2z^2}}{2z}$$
is the generating function for the Narayana numbers, and setting $t=1$ yields the generating function for the Catalan numbers $\Cat_n=\frac{1}{n+1}\binom{2n}{n}$. One can also see this directly by noting that permutations in $\cAv_n(\Sigma)$ are those whose cycle supports are noncrossing and where each cycle can be written as a decreasing sequence, so they are in bijection with noncrossing partitions of $[n]$.
Using Corollary~\ref{cor:sum_of_circuits},  we deduce that the number of positroids on $[n]$ that are a direct sum of circuits is $\Cat_n$.

For $\sigma=(1,3,2,4)$, we have $\sc{F}_\sigma(z)=\frac{z(1-2z)}{1-3z+z^2}$, as shown in Table~\ref{tab:cyclic_permutations-single}.
By Lemma~\ref{lem:intervals-cycles},
$$F_{\{\sigma,(1,3)(2)\}}(t,z)=\frac{1}{1-\frac{tz(1-2z)}{1-3z+z^2}}=\frac{1-3z+z^2}{1-(3+t)z+(1+2t)z^2}.$$
Setting $t=1$ and extracting coefficients, we see that $\cav_n((1,3)(2),(1,3,2,4))=\frac{3^{n-1}+1}{2}$ for $n\ge1$, which agrees with equation~\eqref{eq:A007051}, proving that 
\begin{equation}\label{eq:cycW-size4}
\{(1,2,3),(1)(2)(3)(4)\}\cycW\{(1,3)(2),(1,3,2,4)\}.
\end{equation}

Letting $\Sigma=\{(1,3,2,4),(1,3)(2,4)\}$, Lemma~\ref{lem:noncrossing-cycles}, after simplification, gives the equation
$$z^2F_{\Sigma}(t,z)^3-z\bigl(3+(1-2t)z\bigr)F_{\Sigma}(t,z)^2+\bigl(1+(3-t)z\bigr)F_{\Sigma}(t,z)-1=0.$$
The sequence $\cav_n(\Sigma)$ appears as A049123 in~\cite{oeis}.

Table~\ref{tab:cyclic_patterns_(1,3)(2)or(1,3)(2,4)} uses Lemmas~\ref{lem:intervals-cycles} and~\ref{lem:noncrossing-cycles}
to enumerate permutations that cycle-avoid sets of the form $\Gamma\cup\{(1,3)(2)\}$ and $\Gamma\cup\{(1,3)(2,4)\}$, where $\Gamma$ is each of the sets of cyclic patterns from Table~\ref{tab:cyclic_permutations-multiple}.

\renewcommand{\arraystretch}{1.7}
\begin{table}[htb]
    $$
    \begin{array}{c|c|c}
       \Gamma  &  
       F_{\Gamma\cup\{(1,3)(2)\}}(z) & 
       \text{equation satisfied by $F\coloneqq F_{\Gamma\cup\{(1,3)(2,4)\}}(z)$}\\
       \hline\hline
\{(1,2,3),(1,3,2)\}	 & 
\dfrac{1}{1-z-z^2} &
F=\dfrac{1-z-\sqrt{1-2z-3z^2}}{2z^2} 
\\ \hline   
\{(1,2,3,4),(1,2,4,3)\}	& 
\dfrac{(1-z)^2}{(1-z+z^2)(1-2z-z^2)} &
\twoline{z^4F^4+(z^3-z^2)F^3}{+2zF^2-(1+z)F+1=0} \\ \hline
\{(1,2,3,4),(1,4,2,3)\}	& 
\dfrac{(1-z)^3}{1-4z+5z^2-3z^3}&
\twoline{z^3F^4-(3z^2-z^3)F^3}{+(3z+z^2)F^2-(1+2z)F+1=0} \\ \hline
\{(1,2,3,4),(1,4,3,2)\}	& 
\dfrac{1}{1-z-z^2-2z^3-4z^4-2z^5} &
\twoline{2z^5F^5+4z^4F^4+2z^3F^3+}{z^2F^2+(z-1)F+1=0}
\\ \hline
\{(1,2,4,3),(1,3,4,2)\}	& 
\dfrac{1-z}{1-2z-z^3-2z^4} &
2z^4F^4+z^3F^3+zF^2-F+1=0 \\ \hline
\{(1,3,2,4),(1,4,2,3)\}	& 
\dfrac{1-2z}{1-3z+z^2} &
F=\dfrac{1+z-\sqrt{1-6z+5z^2}}{2z(2-z)} 
\\ \hline
\twoline{\{(1,2,3,4),(1,2,4,3),}{(1,3,2,4)\}} &
\dfrac{1-z}{1-2z-z^3-z^4} &
z^4F^4+z^3F^3+zF^2-F+1=0 \\ \hline
\twoline{\{(1,2,3,4),(1,2,4,3),}{(1,3,4,2)\}} &
\dfrac{1-z}{(1+z^2)(1-2z-z^2+z^3)}&
-z^5F^5+z^4F^4+z^3F^3+zF^2-F+1=0 \\ \hline
\twoline{\{(1,2,3,4),(1,2,4,3),}{(1,4,2,3)\}} & 
\dfrac{(1-z)^2}{1-3z+2z^2-z^3}&
z^2(z-1)F^3+2zF^2-(1+z)F+1=0\\ \hline
\twoline{\{(1,2,3,4),(1,2,4,3),}{(1,4,3,2)\}} &
\dfrac{1}{(1+z)(1-2z+z^2-3z^3)} &
3z^4F^4+2z^3F^3+z^2F^2+(z-1)F+1=0\\ \hline
\twoline{\{(1,2,3,4),(1,2,4,3),}{(1,3,2,4),(1,3,4,2)\}} & 
\dfrac{1-z}{1-2z-z^3+z^5}&
-z^5F^5+z^3F^3+zF^2-F+1=0\\ \hline
\twoline{\{(1,2,3,4),(1,2,4,3),}{(1,3,2,4),(1,4,2,3)\}} & 
\dfrac{1-z}{1-2z-z^3}&
z^3F^3+zF^2-F+1=0\\  \hline
\threeline{\{(1,2,3,4),(1,2,4,3),}{(1,3,2,4),(1,3,4,2),}{(1,4,2,3)\}} &
\dfrac{1-z}{1-2z-z^3+z^4}&
-z^4F^4+z^3F^3+zF^2-F+1=0
    \end{array}
    $$
    \caption{Enumeration of permutations that cycle-avoid sets consisting of cyclic patterns and one of $(1,3)(2)$ or $(1,3)(2,4)$.}
    \label{tab:cyclic_patterns_(1,3)(2)or(1,3)(2,4)}
\end{table}

Let us look at the first and the sixth rows of the table.
For $\Gamma=\{(1,2,3),(1,3,2)\}$, we have $\sc{F}_\Gamma(z)=z+z^2$, and so Lemma~\ref{lem:intervals-cycles} gives
$$F_{\Gamma\cup\{(1,3)(2)\}}(t,z)=\frac{1}{1-tz-tz^2},$$
from where we see that $\cav_n((1,2,3),(1,3,2),(1,3)(2))$ is the $(n+1)$st Fibonacci number.

By Lemma~\ref{lem:noncrossing-cycles}, letting  $\Sigma=\Gamma\cup\{(1,3)(2,4)\}$, we get the equation
$$F_{\Sigma}(t,z)=1+t\left(z F_{\Sigma}(t,z)+z^2 F_{\Sigma}(t,z)^2\right),$$ 
from where
\begin{equation}\label{eq:Motzkin}
    F_{\Sigma}(t,z)=\frac{1-tz-\sqrt{1-2tz+(t^2-4t)z^2}}{2tz^2}.
\end{equation}
Setting $t=1$, we obtain the generating function for the Motzkin numbers.

Now let $\Gamma=\{(1,3,2,4),(1,4,2,3)\}$. Permutations that cycle-avoid $\Sigma=\Gamma\cup\{(1,3)(2)\}$ are the unimodal (equivalently, Boolean) permutations from Section~\ref{sec:unimodal}, which are known to be counted by the odd-indexed Fibonacci numbers \cite{tenner}. We recover this fact by taking the ordinary generating function for unimodal cycles 
    $$\sc{F}_{\Gamma}(z)=\frac{z(1-z)}{1-2z}$$
from Table~\ref{tab:cyclic_permutations-multiple}, 
and then applying Lemma~\ref{lem:intervals-cycles} to obtain
    $$F_{\Sigma}(t,z)=\frac{1-2z}{1-(2+t)z+tz^2}.$$
Setting $t=1$, we get 
$$F_{\Sigma}(z)=\frac{1-2z}{1-3z+z^2},$$
where the coefficient of $z^n$ is the Fibonacci number $\Fib_{2n-1}$, agreeing with~\cite{edelman1987inversions,tenner}.

On the other hand, if $\Sigma=\Gamma\cup\{(1,3)(2,4)\}$, Lemma~\ref{lem:noncrossing-cycles} gives the equation
$$F_{\Sigma}(t,z)=1+t\,\frac{zF_{\Sigma}(t,z)(1-zF_{\Sigma}(t,z))}{1-2zF_{\Sigma}(t,z)},$$
from where 
$$F_{\Sigma}(t,z)=\frac{1+(2-t)z-\sqrt{1-2(2+t)z+(4+t^2)z^2}}{2z(2-tz)}.$$
Setting $t=1$ we obtain 
$$F_{\Sigma}(z)=\dfrac{1+z-\sqrt{1-6z+5z^2}}{2z(2-z)}.$$
This generating function matches sequence A033321 in~\cite{oeis}, and it also counts permutations avoiding several sets of three size-$4$ classical patterns.

\subsection{The set $\{(1,3)(2,4),(1,3,5,2,4),(1,4,2,5,3)\}$ and graphic positroids}
\label{sec:shallow-enumeration}
This set of patterns played a prominent role in Section~\ref{sec:characterization}.
    As we saw in Theorems~\ref{thm:graphic-pattern} and~\ref{thm:shallow-pattern}, permutations that cycle-avoid this set are precisely those that correspond to graphic positroids, and they also coincide with shallow and with unlinked permutations. Unlinked permutations were enumerated by Cornwell and McNew~\cite{cornwell2022unknotted}, using bijections to rooted signed binary trees. In this subsection, we use our simple characterization in terms of cycle-avoidance to give a more direct derivation of their generating function.
    Table~\ref{tab:sets} lists the new sets of patterns considered in this subsection and the next.

    \renewcommand{\arraystretch}{2}
\begin{table}[htb]
    $$
    \begin{array}{c|c|c}
       \Sigma  & F_\Sigma(z) &  \text{OEIS~\cite{oeis}}
       \\
       \hline\hline
\{(1,3)(2,4),(1,3,5,2,4),(1,4,2,5,3)\} & \twoline{z^2 F_\Sigma(z)^3 + (1-3z+z^2) F_\Sigma(z)^2}{- (2-3z) F_\Sigma(z) +1 =0} &  
\text{A301897} \\ \hline 
\{(1)(2),(1,3,5,2,4),(1,4,2,5,3)\} & 1+z\,\dfrac{3-z-\sqrt{1-6z+z^2}}{2} & 
\text{A155069} \\ \hline
\{(1,2,3),(1,4)(2,3)\} & 1-\dfrac{2z^2}{1-3z+2z^2-\sqrt{1-2z-3z^2}} & 
\text{A054391} 
    \end{array}
    $$
    \caption{Enumeration of permutations that cycle-avoid some sets of patterns not included in previous tables.}
    \label{tab:sets}
\end{table}

    In order to apply Lemma~\ref{lem:noncrossing-cycles}, we first need to enumerate cyclic permutations that cycle-avoid the set $\Gamma=\{(1,3,5,2,4),(1,4,2,5,3)\}$.
    We will show how these are related to separable permutations, which are permutations that avoid the patterns $2413$ and $3142$ using the classical notion from Definition~\ref{def:classical-patterns}. Denoting by $\Av_n(2413,3142)$ the set of separable permutations in $\S_n$, it is known~\cite{West} that 
    \begin{equation}\label{eq:Schroeder}
    \sum_{n\ge1} \card{\Av_n(2413,3142)} z^n =\frac{1-z-\sqrt{1-6z+z^2}}{2},
    \end{equation}
    the generating function for the large Schr\"oder numbers.

    \begin{lemma}\label{lem:separable}
        Let $\pi\in\C_{n}$, and write it as $\pi=(1,a_2,\dots,a_n)$ in cycle notation.
        Then $\pi$ cycle-avoids $(1,3,5,2,4)$ and $(1,4,2,5,3)$ if and only if $a_2\dots a_n$ avoids $2413$ and $3142$.
    \end{lemma}

    \begin{proof}
    By Lemma~\ref{lem:cycles-to-sequences}, $\pi=(1,a_2,\dots,a_n)$ cycle-avoids $(1,3,5,2,4)$ and $(1,4,2,5,3)$ if and only if $a_2\dots a_n$ avoids $\{3524,52413,24135,41352\}$ and $\{4253,25314,53142,31425\}$. But avoiding these eight patterns is equivalent to avoiding $2413$ and $3142$. Indeed, $3524$ and $4253$ are order-isomorphic to $2413$ and $3142$, respectively, and each of the six patterns of size 5 in the two above sets contains one of these two patterns.
\end{proof}

\begin{theorem}\label{thm:shallow-GF}
For $\Sigma=\{(1,3)(2,4),(1,3,5,2,4),(1,4,2,5,3)\}$, the generating function $F_\Sigma(t,z)$ satisfies the algebraic equation
\[
t z^2 F_\Sigma(t,z)^3 + \left(1-3tz+(2t^2-t)z^2\right) F_\Sigma(t,z)^2 - (2-3tz) F_\Sigma(t,z) +1 =0.
\]    
\end{theorem}

\begin{proof}
Let $\Gamma=\{(1,3,5,2,4),(1,4,2,5,3)\}$. By Lemma~\ref{lem:separable}, cyclic permutations that cycle-avoid $\Gamma$ are those of the form $(1,a_2,\dots,a_n)$, where $a_2\dots a_n$ avoids $2413$ and $3142$. By equation~\eqref{eq:Schroeder}, their generating function is
    \begin{equation}\label{eq:S(z)} \sc{F}_\Gamma(z)=z\left(1+\frac{1-z-\sqrt{1-6z+z^2}}{2}\right). \end{equation}
We deduce from Lemma~\ref{lem:noncrossing-cycles} that the generating function $F_\Sigma(t,z)$ satisfies the equation
\begin{align*} F_\Sigma(t,z) &= 1+t\,\sc{F}_\Gamma\left(z F_\Sigma(t,z)\right)\\
&= 1+t z F_\Sigma(t,z)\left(1+\frac{1-z F_\Sigma(t,z)-\sqrt{1-6z F_\Sigma(t,z)+z^2 F_\Sigma(t,z)^2}}{2}\right).
\end{align*}
After some algebraic manipulations, this is equivalent to the stated equation.
\end{proof}

    As expected, the equation for $F_\Sigma(t,z)$ in Theorem~\ref{thm:shallow-GF} coincides with the expression in \cite[Thm.\ 30]{cornwell2022unknotted} for the generating function for unlinked permutations where $t$ marks the number of cycles. 
    
As an immediate consequence of Lemma~\ref{lem:separable}, we recover the fact that unknotted cycles are counted by the large Schr\"oder numbers. This was shown by Cornwell and McNew \cite[Thm.~1]{cornwell2022unknotted}, and also by Berman and Tenner \cite[Cor.~31]{Berman_Tenner_2022} in their equivalent description as shallow cyclic permutations. Here we use the description from Corollary~\ref{cor:shallow-cycle} in terms of cycle-avoidance.

\begin{corollary}
    For every $n\ge1$, $\cav_n((1)(2),(1,3,5,2,4),(1,4,2,5,3))$ equals the $(n-1)$st large Schr\"oder number.    
\end{corollary}

\begin{proof}
    A permutation cycle-avoids $(1)(2)$ if and only if it is cyclic. By Lemma~\ref{lem:separable}, cyclic permutations in $\S_n$ that cycle-avoid $(1,3,5,2,4)$ and $(1,4,2,5,3)$ are in bijection with separable permutations in $\S_{n-1}$, which are counted  by the $(n-1)$st large Schr\"oder number~\cite{West}.  
\end{proof}

We also recover the formula from \cite[Cor.\ 25]{Berman_Tenner_2022} for the number of shallow involutions. Here we use the description from Corollary~\ref{cor:shallow-involution} in terms of cycle-avoidance.

\begin{corollary}\label{cor:shallow-involutions}
    For every $n\ge1$, $\cav_n((1,2,3),(1,3,2),(1,3)(2,4))$ equals the $n$th Motzkin number.    
\end{corollary}

\begin{proof}
We already showed this in equation~\eqref{eq:Motzkin}, describing the first row of Table~\ref{tab:cyclic_patterns_(1,3)(2)or(1,3)(2,4)}. 

Alternatively, here is a direct bijective proof. Permutations that cycle-avoid $(1,3)(2,4)$ are those whose cycle supports are noncrossing. On the other hand, permutations that cycle-avoid $(1,2,3)$ and $(1,3,2)$ are involutions, so all their cycles have size $1$ or $2$. Involutions whose cycle supports are noncrossing are precisely noncrossing partial matchings on $[n]$, which are counted by the Motzkin numbers.
\end{proof}

\begin{remark}
An argument similar to the one in the proof of Corollary~\ref{cor:shallow-involutions} shows that permutations that cycle-avoid $\{(1,2,3),(1,3,2),(1,4)(2,3)\}$ are in bijection with {\em nonnesting} partial matchings on $[n]$, i.e., partial matchings with no two arcs $(i_1,i_4)$ and $(i_2,i_3)$ where $i_1<i_2<i_3<i_4$. The well-known bijection between noncrossing and nonnesting partial matchings~\cite{CDDSY} implies that 
\begin{equation}\label{eq:cycW-3patterns}
\{(1,2,3),(1,3,2),(1,3)(2,4)\}\cycW\{(1,2,3),(1,3,2),(1,4)(2,3)\}.
\end{equation}
\end{remark}

By Theorem~\ref{thm:graphic-pattern}, Postnikov's bijection $\pi\mapsto\pi^:_P$ from Theorem~\ref{thm:postnikov-bijection} restricts to a bijection between graphic positroids on $[n]$ and decorated permutations on $[n]$ that cycle-avoid $\{(1,3)(2,4),\allowbreak(1,3,5,2,4),\allowbreak(1,4,2,5,3)\}$.
Next, we modify the proof of Theorem~\ref{thm:shallow-GF} to enumerate such decorated permutations.

Let $G(t,z)$ be the ordinary generating function for decorated permutations on $[n]$ that cycle-avoid $\{(1,3)(2,4),(1,3,5,2,4),(1,4,2,5,3)\}$, where $t$ marks the number of cycles. By Theorem~\ref{thm:graphic-pattern} and Proposition~\ref{prop:connected-components}, this is also the generating function for graphic positroids, where $z$ marks the size of the ground set and $t$ marks the number of $2$-connected components. 

\begin{theorem}\label{thm:shallow-GF-decorated}
The generating function $G(t,z)$ satisfies the algebraic equation
\[
t z^2 (1-tz) G(t,z)^3 + \left(1-5tz+(6t^2-t)z^2\right) G(t,z)^2 - (2-5tz) G(t,z) +1 =0.
\]    
\end{theorem}

\begin{proof}
As in the proof of Theorem~\ref{thm:shallow-GF}, which relied on Lemma~\ref{lem:noncrossing-cycles}, we decompose decorated permutations that cycle-avoid $\{(1,3)(2,4),(1,3,5,2,4),(1,4,2,5,3)\}$ by considering the cycle containing~$1$. The only difference is that now, since fixed points can receive two colors, the generating function for decorated permutations that consist of one cycle and cycle-avoid $\Gamma=\{(1,3,5,2,4),(1,4,2,5,3)\}$ is $z+\sc{F}_\Gamma(z)$, where $\sc{F}_\Gamma(z)$ is the generating function from equation~\eqref{eq:S(z)}.
Thus, our decomposition now yields the equation
\begin{align*} G(t,z) &= 1+tz\,G(t,z)+t\,\sc{F}_\Gamma\left(z G(t,z)\right)\\
&= 1+t z G(t,z)\left(2+\frac{1-z G(t,z)-\sqrt{1-6z G(t,z)+z^2 G(t,z)^2}}{2}\right),
\end{align*}
which, after some algebraic manipulations, is equivalent to the stated equation.
\end{proof}

The first few coefficients of the series expansion of $G(1,z)$, which count graphic positroids on $[n]$, for $1\le n\le 14$, are
$$2,5,16,64,304,1631,9524,59044,382312,2557410,17541704, 122727424, 872472384,6284502139.$$
This sequence does not currently appear in~\cite{oeis}.

\subsection{The set $\{(1,2,3),(1,4)(2,3)\}$}\label{sec:other}

The enumeration of permutations that cycle-avoid $\Sigma=\{(1,2,3),(1,4)(2,3)\}$ does not follow from the previous sections, but it relates to other interesting combinatorial objects.

A permutation cycle-avoids $(1,4)(2,3)$ if, for any four elements $i_1<i_2<i_3<i_4$, it is not the case that $i_1,i_4$ belong to one cycle whereas $i_2,i_3$ belong to another. 
In terms of the set partition of $[n]$ determined by the cycle supports of $\pi\in\cAv(\Sigma)$, the property of not having $i_1,i_4$ in one block and $i_2,i_3$ in another block for any $i_1<i_2<i_3<i_4$ is sometimes referred to as being {\em $abba$-free} \cite{Klazar}. With the notation from~\cite{Mansour}, it is also equivalent to requiring that the canonical sequential form of the partition avoids the patterns $1221$ and $12112$. 
Note that this condition is more restrictive than being {\em nonnesting}: the partition of $[5]$ into two blocks $\{1,3,5\}$ and $\{2,4\}$ is nonnesting but not $abba$-free.

By adding that $\pi$ cycle-avoids $(1,2,3)$ as well, each cycle of $\pi$ is uniquely determined by its support, and so we obtain a straightforward bijection between $\cAv_n(\Sigma)$ and $abba$-free partitions of~$[n]$.

A generating function for $abba$-free partitions was first found by Klazar \cite[Thm.~3.7]{Klazar}, see also \cite{Mansour,bloom-saracino} for other derivations using the kernel method. Here we give a different proof by describing a bijection between $abba$-free partitions and Motzkin paths with two types of level steps at height~$1$. Recall that a {\em Motzkin path} of length $n$ is a lattice path from $(0,0)$ to $(n,0)$ with steps $U=(1,1)$, $D=(1,-1)$ and $L=(1,0)$ that stays weakly above the $x$-axis. Consider a modification of Motzkin paths where some of the level steps at height (i.e. $y$-coordinate) $1$ can be colored red, we denote such steps by $L'=(1,0)$ to distinguish them from the uncolored level steps $L$. Let $\M_n$ be the set of modified Motzkin paths of length $n$.

Given a partition of $[n]$, as we read the numbers from $1$ to $n$, we will say that the minimum element of a non-singleton block {\em opens} a block, and that the maximum element {\em closes} the block.
For a partition to be $abba$-free, the non-singleton blocks must be closed in the same order in which they were opened. Additionally, if some element neither opens nor closes a block, it must either be a singleton block, or it must be a middle (i.e. neither minimum nor maximum) element of the only open block. 

These observations allow us to construct a bijection between $abba$-free partitions of $[n]$ and the set $\M_n$. For each $i$ from $1$ to $n$, we draw a step of the path as follows:
\begin{itemize}
    \item if $i$ opens a non-singleton block, draw a $U$ step;
    \item if $i$ closes a non-singleton block (necessarily the oldest open one), draw a $D$ step;
    \item if $i$ is a singleton block, draw an $L$ step;
    \item if $i$ is a middle element (necessarily of the only open block), draw an $L'$ step.
\end{itemize}
This bijection has the property that the number of blocks of the partition equals the number of $U$ and $L$ steps of the path, since these correspond to the minimum elements of non-singleton and singleton blocks, respectively.

\begin{theorem}
    For $\Sigma=\{(1,2,3),(1,4)(2,3)\}$, we have
    $$F_\Sigma(t,z)=1-\frac{2t^2z^2}{(1-tz)(1-2tz)-\sqrt{1-2tz-t(4-t)z^2}}.$$
\end{theorem}

\begin{proof}
    Using the above bijections, $F_\Sigma(t,z)$ is the ordinary generating function for 
    $abba$-free partitions where $z$ marks the size and $t$ marks the number of blocks, and also for modified Motzkin paths where $z$ marks the length and $t$ marks the number of $U$ and $L$ steps. We will use the latter interpretation to compute $F_\Sigma(t,z)$.

    First let $M(t,z)$ be the generating function for (regular) Motzkin paths where $t$ marks the number of $U$ and $L$ steps. The usual decomposition gives
    $$M(t,z)=1+tzM(t,z)+tz^2M(t,z)^2,$$
    from where $$M(t,z)=\frac{1-tz-\sqrt{1-2tz-t(4-t)z^2}}{2tz^2}.$$

    Now we can view paths in $\M_n$ as sequences of $L$ steps at height $0$ and blocks of the form $U P D$, where $P$ is a Motzkin path with steps $L$ and $L'$ at height $0$ (which is height $1$ in the original path). This gives the expression
    $$F_\Sigma(t,z)=\frac{1}{1-tz-\dfrac{tz^2}{1-(1+t)z-tz^2M(t,z)}},$$
    which simplifies to the stated formula.
\end{proof}

Setting $t=1$, the expression
$$F_\Sigma(z)=1-\frac{2z^2}{1-3z+2z^2-\sqrt{1-2z-3z^2}}$$
coincides with the formula obtained in~\cite{Mansour} by interpreting $abba$-free partitions as those whose canonical sequential form avoids the patterns $1221$ and $12112$, and then using the kernel method to enumerate these.

\subsection{Pairs of patterns of size $3$}\label{sec:pairs_size3}

In this section we consider all pairs of patterns of size $3$. By the inverse and reverse-complement symmetries from Lemma~\ref{lem:cycW}, plus the additional non-trivial equivalence from equation~\eqref{eq:cycW-size3}, these pairs of patterns fall into $7$ cycle-Wilf equivalence classes, listed in Table~\ref{tab:pairs_size3}.
The first two rows of the table have already been discussed. Let us briefly explain how the other formulas are obtained.

    \renewcommand{\arraystretch}{1.5}
\begin{table}[htb]
    $$
    \begin{array}{c|c|c}
       \Sigma  & \cav_n(\Sigma) &  \text{OEIS~\cite{oeis}}
       \\ \hline\hline
       \twoline{\{(1)(2)(3),(1,2,3)\}\cycW}{\{(1,3)(2),(1,2,3)\}} & 2^{n-1} & \text{A000079} \\ \hline 
       \{(1,2,3),(1,3,2)\} & \text{number of involutions in $\S_n$} & \text{A000085} \\ \hline 
       \{(1)(2,3),(1,2,3)\} & \displaystyle\binom{n}{2}+1 & \text{A000124}\\ \hline 
       \{(1)(2,3),(1,2)(3)\} & (n-1)!+2 & \text{N/A} \\ \hline 
       \{(1)(2,3),(1,3)(2)\} & \displaystyle\sum_{i=0}^{n-1}i! & \text{A003422} \\ \hline 
       \{(1)(2)(3),(1)(2,3)\} & (n+1)(n-2)! & \text{A052572} \\ \hline 
       \{(1)(2)(3),(1,3)(2)\} & (n-1)!+\displaystyle\sum_{i=1}^{n-1}(i-1)!(n-i-1)! & \text{N/A}
    \end{array}
    $$
    \caption{Enumeration of the $7$ cycle-Wilf equivalence classes of pairs of patterns of size~$3$, for $n\ge3$.}
    \label{tab:pairs_size3}
\end{table}

Recall from the derivation of equation~\eqref{eq:(1)(2,3)} that permutations in $\cAv_n((1)(2,3))$, other than the identity, have a cycle that consists of the elements $\{1,2,\dots,i,j\}$ for some $1\le i<j\le n$, and the remaining elements are fixed points. Here is how the enumeration argument changes when also requiring cycle-avoidance of another pattern $\sigma$:
\begin{itemize}
    \item $\sigma=(1,2,3)$ forces the non-trivial cycle to be $(j,i,\dots,2,1)$. Thus, non-identity permutations in $\cAv_n((1)(2,3),\allowbreak(1,2,3))$ are determined by the choices of $i$ and $j$, of which there are~$\binom{n}{2}$.
    \item $\sigma=(1,2)(3)$ forces $j=n$ and $i\in\{1,n-1\}$, and so $\cav_n((1)(2,3),(1,2)(3))=1+1+(n-1)!$.
    \item  $\sigma=(1)(2)(3)$ forces the permutation to have at most two cycles. For $n\ge3$, this means that   $i\in\{n-2,n-1\}$ and that the identity should not be included, giving $\cav_n((1)(2)(3),(1)(2,3))=2(n-2)!+(n-1)!=(n+1)(n-2)!$ for $n\ge3$.
    \item $\sigma=(1,3)(2)$ forces the cycle supports to be intervals, so $j=i+1$. This gives $\cav_n((1)(2,3),\allowbreak(1,3)(2))=1+\sum_{i=1}^{n-1}i!$. 
\end{itemize}

Finally, permutations in $\cAv_n((1)(2)(3),(1,3)(2))$ are those whose cycle supports are intervals and have at most two cycles. 
For those with exactly two cycles, their supports are $\{1,2,\dots,i\}$ and $\{i+1,i+2,\dots,n\}$ for some $1\le i\le n-1$, and so there are $(i-1)!(n-i-1)!$ of them for each~$i$.

\section{Further research}\label{sec:further}

We believe that the notion of cycle-avoidance on permutations is natural and useful, and that it deserves further study. Many of the questions that have been studied for classical pattern avoidance have analogues in the setting of cycle-avoidance.

The work in Section~\ref{sec:characterization} may likely be extended by finding other interesting sets of permutations that can be characterized using cycle-avoidance. We also expect that many more enumerative results can be obtained for permutations that cycle-avoid patterns or sets of patterns, adding to the ones that we discussed in Sections \ref{sec:enumeration}, \ref{sec:single} and~\ref{sec:sets}.

A natural question concerns the new notion of cycle-Wilf equivalence. We have seen that the only equivalences for single patterns of size up to $5$ arise from the inverse and reverse-complement symmetries described in Lemma~\ref{lem:cycW}. 

\begin{question}
   Is there a pair of cycle-Wilf equivalent patterns $\sigma\cycW\tau$ that are not related to each other by trivial symmetries (i.e., inverse and reverse-complement)?
\end{question}

In the classical case, there is a well-known exponential upper bound on the number of permutations in $\S_n$ that avoid a given pattern~\cite{marcus-tardos}. While we have seen that the analogous statement is not true in the setting of cycle-avoidance, one could try to describe the possible asymptotic behaviors of the sequences $\cav_n(\sigma)$.

Finally, it would also be interesting to study the poset of all permutations ordered by cycle-containment, described at the end of Section~\ref{sec:cycle-avoidance}. As in the analogous poset for classical pattern containment~\cite{spielman-bona}, it is not hard to see that this poset has infinite antichains. For example, one such antichain is given by some of the patterns in Theorem~\ref{thm:ternary}, namely
$$\left\{ (1,4)(3,6)\dots(2i-3,2i)(2i-1,2) : i\ge3 \right\}.$$
Indeed, for each of these patterns, the graph that describes crossings among its cycles is the cycle graph $C_i$. Cycle-containment between two of these patterns would require $C_i$ to be an induced subgraph of $C_j$ for $i\neq j$, which is not the case. 
On the other hand, questions about the M\"obius function and the topology of intervals of this poset have not yet been explored.

\subsection*{Acknowledgements}
The authors thank Nathan McNew for helpful conversations.
The first author was partially supported by Simons Collaboration Grant \#929653.  

No AI tools were used to obtain the mathematical results or to write the text in this manuscript. Claude Opus 5.5 was used to generate data to check the initial terms of the generating functions, to help generate Figure~\ref{fig:poset}, and to proofread the paper.

\printbibliography

\end{document}